\documentclass[11pt,a4paper]{article}
\usepackage[T1]{fontenc}
\usepackage{lmodern,amsmath,amssymb,amsthm,mathtools}
\usepackage{indentfirst}
\usepackage[margin=23mm,headheight=14pt]{geometry}
\usepackage[expansion=false]{microtype}
\usepackage{xcolor}
\usepackage[colorlinks=true,linkcolor=black,citecolor=black,urlcolor=black]{hyperref}
\hypersetup{pdftitle={Distribution of random multiplicative sums over short moving intervals, with proper normalization}}
\allowdisplaybreaks[2]
\newtheorem{theorem}{Theorem}
\newtheorem{lemma}{Lemma}[section]
\newcommand{\ii}{\mathrm{i}}
\newcommand{\E}{\mathbb E}
\newcommand{\Prob}{\mathbb P}
\newcommand{\R}{\mathbb R}
\newcommand{\C}{\mathbb C}
\newcommand{\Z}{\mathbb Z}
\newcommand{\F}{\mathcal F}
\newcommand{\ind}{\mathbf 1}
\newcommand{\op}{o_{\mathbb P}}

\newcommand{\convp}{\xrightarrow{\mathbb P}}
\newcommand{\convd}{\xrightarrow{\mathrm d}}
\newcommand{\PP}{\mathbb P}
\title{Distribution of random multiplicative sums over short moving intervals, with proper normalization}
\author{%
  Renjie Zhu\textsuperscript{a} and
  Tianping Zhang{%
    \thanks{%
      Corresponding author: Tianping Zhang.\newline
      E-mail addresses: \texttt{zhurenjie@snnu.edu.cn} (Renjie Zhu),
      \texttt{tpzhang@snnu.edu.cn} (Tianping Zhang).%
    }%
  }\\[0.8em]
  {\scriptsize
   \textsuperscript{a}School of Mathematics and Statistics,
   Shaanxi Normal University, Xi'an, Shaanxi 710119, P.\ R.\ China}\\[0.25em]
  {\scriptsize
   \textsuperscript{b}Research Center for Number Theory and Its Applications,
   Northwest University, Xi'an, Shaanxi 710127, P.\ R.\ China}%
}
\date{}
\renewenvironment{abstract}
  {\par\smallskip\noindent\textbf{Abstract.}\enspace\ignorespaces}
  {\par\smallskip}

\begin{document}
\maketitle
\vspace{-16pt}
\begin{abstract}
Let $f$ be a Steinhaus or Rademacher random multiplicative function. Suppose that $H\to\infty$, $H=o(X)$ and $1\le L\le X$. We choose $x$ uniformly from $\{X,\ldots,X+L-1\}$. We determine the range of $L$ for which
\[
 \frac{1}{\sqrt{v_{\nu}(X,H)}}\sum_{x<n\le x+H} f(n)
 \xrightarrow{\mathrm d}
 \begin{cases}
  \mathcal{CN}(0,1), & \text{if $f$ is Steinhaus},\\[3pt]
  \mathcal N(0,1), & \text{if $f$ is Rademacher}
 \end{cases}
\]
holds for almost all $f$.
For Steinhaus functions ($\nu=1$) this holds if and only if $L/H\to\infty$. For Rademacher functions ($\nu=2$) the only additional condition is that the proportion of square-free integers in $(X,X+L]$ tend to $6/\pi^2$. The normalizing factors are asymptotic to those obtained for a fixed starting point by Harper, Soundararajan and Xu and by Zhu and Zhang, respectively. We extend the Steinhaus result of Pandey, Wang and Xu to the full range of short intervals and obtain, to our knowledge, the first such result for Rademacher functions.

\end{abstract}
\smallskip


\section{Introduction}\label{sec:intro}

Let $f$ be a Steinhaus or Rademacher random multiplicative function. In the former case we choose the values $f(p)$ at the primes independently and uniformly on the unit circle and put $f(n)=\prod_{p^a\parallel n}f(p)^a$. In the latter case we take independent random variables $\varepsilon_p$ with $\Prob(\varepsilon_p=1)=\Prob(\varepsilon_p=-1)=1/2$ and put $f(n)=\mu^2(n)\prod_{p\mid n}\varepsilon_p$, so that $f$ is supported on the square-free integers. We are interested in the distribution of the short sum
\[
 S_f(u,H)=\sum_{u<n\le u+H}f(n).
\]

We fix a realization of $f$ and choose the starting point at random. Harper~\cite[\S\,1.2, question~(iv)]{Harper} asked about the distribution of such sums as the starting point varies over a long interval. In the Steinhaus case a first answer was given by Pandey, Wang and Xu~\cite[Theorem~1.2]{PWX}. They proved that for almost all Steinhaus functions $f$, if $U$ is chosen uniformly from $\{1,\ldots,X\}$,
\[
 \frac{S_f(U,H)}{\sqrt H}\convd\mathcal{CN}(0,1),
\]
provided $H\to\infty$ and $H\ll X/(\log X)^{W(X)}$, where $W(X)\to\infty$ may grow arbitrarily slowly. Here $\mathcal{CN}(0,1)$ denotes a standard complex Gaussian random variable $(N_1+\mathrm{i}N_2)/\sqrt{2}$, where $N_1$ and $N_2$ are independent standard real Gaussian random variables with mean $0$ and variance $1$.

After the proof of their Theorem~1.2, Pandey, Wang and Xu~\cite{PWX} suggested that similar results should hold in the (extended) Rademacher case. Here we consider the Rademacher function supported on the square-free integers.

In their concluding remarks, Pandey, Wang and Xu~\cite[\S\,4]{PWX} asked about the distribution of these sums over the whole range of $H$. In particular, can we still obtain a Gaussian limit for longer intervals if we choose a suitable normalization?

Another natural question is how short an interval of starting points suffices for a Gaussian limit. To this end we choose $U$ uniformly from $\{X,\ldots,X+L-1\}$, where $1\le L\le X$. Since $S_f(u,H)$ and $S_f(u+1,H)$ have $H-1$ terms in common, it is natural to compare $L$ with $H$.

As for the first question, we recall what is known when the starting point $X$ is fixed and $f$ is random. For Rademacher functions, Chatterjee and Soundararajan~\cite[Corollary~1.2 and the discussion following it]{CS} obtained a central limit theorem for $X^{1/5}\log X\ll H=o(X/\log X)$, with the square root of the number of square-free integers in $(X,X+H]$ as normalizing factor. Later, Soundararajan and Xu~\cite[Corollaries~1.2 and~9.2]{SX} proved that
\[
 \frac{S_f(X,H)}{\sqrt H}\convd\mathcal{CN}(0,1)
 \quad\text{and}\quad
 \frac{S_f(X,H)}{\sqrt{\sum_{X<n\le X+H}\mu^2(n)}}\convd\mathcal N(0,1)
\]
in the Steinhaus and Rademacher cases, respectively. The first result holds for $H\to\infty$ and $H\le X/(\log X)^{2\log2-1+\varepsilon}$, and the second for $X^{1/5}\log X\ll H\le X/(\log X)^{2\log2-1-\varepsilon}$, where $\varepsilon>0$ is fixed and sufficiently small.

How much further can we enlarge the range of $H$? A striking result of Harper~\cite[Theorems~1 and~2]{HarperLow}, resolving a conjecture of Helson, is that in both models
\[
 \E\left|\sum_{n\le X}f(n)\right|
 \asymp\frac{\sqrt X}{(\log\log X)^{1/4}}.
\]
By Markov's inequality the sum divided by $\sqrt X$ tends to zero in probability. A similar phenomenon occurs for short intervals when $H$ is sufficiently close to $X$.

More precisely, Caich~\cite[Theorem~1.1]{Caich} proved in both models that
\[
 \frac{S_f(X,H)}{\sqrt H}\convp0,
\]
whenever $H\to\infty$, $H=o(X)$ and $\log(X/H)=o(\sqrt{\log\log X})$.

For Steinhaus functions, Harper, Soundararajan and Xu~\cite[Theorem~1.1]{HSX} obtained a Gaussian limit throughout the range $H\to\infty$, $H=o(X)$ by changing the normalization. In the Rademacher case the result of Zhu and Zhang~\cite[Corollary~1.2]{R}, combined with~\cite[Corollary~9.2]{SX}, gives the corresponding result for $X^{1/5}\log X\ll H=o(X)$. More precisely, in the respective ranges we have
\[
 \frac{S_f(X,H)}{\sqrt{v_1(X,H)}}\convd\mathcal{CN}(0,1)
 \quad\text{and}\quad
 \frac{S_f(X,H)}{\sqrt{v_2(X,H)}}\convd\mathcal N(0,1),
\]
where we give the expressions for $v_1(X,H)$ and $v_2(X,H)$ in \eqref{eq:normalization} below.

Our second question also arises in the study of character sums. Let $p$ be prime and choose $U_p$ uniformly from $\{0,\ldots,p-1\}$. Suppose that $H=o(p)$ and $\log(p/H)=o(\log p)$. Harper~\cite[Theorems~3 and~4]{Harper} proved the following limits, the first for the quadratic character modulo $p$ for almost all primes $p$, and the second for almost all non-real characters modulo each prime $p$.
\[
 \frac{1}{\sqrt H}\sum_{U_p<n\le U_p+H}\chi(n)
 \convd
 \begin{cases}
  \mathcal N(0,1), & \text{if $\chi$ is quadratic},\\[3pt]
  \mathcal{CN}(0,1), & \text{if $\chi$ is non-real}.
 \end{cases}
\]

For very short sums of Legendre symbols, Nosal~\cite[Theorem~1]{Nosal} showed that one can considerably shorten the interval from which the starting point is chosen. Let $g$ be an increasing function satisfying the regularity condition in his theorem, with $g(p)\to\infty$ and $g(p)\ll_\varepsilon p^\varepsilon$ for every $\varepsilon>0$. If we choose $U_p$ uniformly from $\{1,\ldots,\lfloor g(p)\rfloor\}$, then for almost all primes $p$,
\[
 \frac{1}{\sqrt H}\sum_{U_p<n\le U_p+H}\left(\frac np\right)
 \convd\mathcal N(0,1),
\]
where $H\to\infty$ and $\log H=o(\log g(p))$. In particular, $g(p)=(\log p)^A$ is admissible for any fixed $A>0$, so only $\lfloor(\log p)^A\rfloor$ possible starting points are needed.

Returning to random multiplicative functions, we determine how short we may take $L$ and still obtain a Gaussian limit with the same normalization as for a fixed starting point. In both models we allow $H\to\infty$ throughout the range $H=o(X)$.

\subsection{Main results}

Throughout the paper $X,H,L$ are deterministic positive integers, with $X\to\infty$, $H\to\infty$ and $H=o(X)$. We write $\nu=1$ in the Steinhaus case and $\nu=2$ in the Rademacher case. Put
\begin{equation}\label{eq:normalization}
 v_{\nu}(X,H)=c_{\nu}H b(\kappa),
\end{equation}
with $\kappa=\frac{\log(X/H)}{\sqrt{2\log\log X}}$ and $b(a)=\Prob(|N(0,1)|\le a)$, where $c_1=1$ and $c_2=\frac{6}{\pi^2}$. The scales $v_1$ and $v_2$ are given, up to asymptotic equivalence, by~\cite[(1.2)]{HSX} and~\cite[Corollary~1.2]{R}, respectively.

\begin{theorem}\label{th:steinhaus}
Suppose that $H\to\infty$ and $H=o(X)$ as $X\to\infty$. Let $U$ be uniform on $\{X,\ldots,X+L-1\}$, where $1\le L\le X$. The convergence
\begin{equation}\label{eq:s-clt}
 \frac{S_f(U,H)}{\sqrt{v_1(X,H)}}\convd\mathcal{CN}(0,1)
\end{equation}
holds for almost all Steinhaus realizations $f$ if and only if $L/H\to\infty$.
\end{theorem}

Here and below, as in~\cite[Theorem~1.2]{PWX}, ``almost all'' means that the set of such realizations has probability $1-o(1)$ as $X\to\infty$.\footnote{More precisely, for the prescribed sequences $H=H(X)$ and $L=L(X)$, there are measurable sets $\mathcal G_X$ of realizations of $f$ with $\Prob_f(\mathcal G_X)=1-o(1)$ such that the stated convergence in distribution holds for every choice of $f_X\in\mathcal G_X$.} For each such $f$ only $U$ is random.

For an interval $I$, let $\mathcal T(I)$ denote the set of square-free integers in $I$.

\begin{theorem}\label{th:rademacher}
Suppose that $H\to\infty$ and $H=o(X)$ as $X\to\infty$. Let $U$ be uniform on $\{X,\ldots,X+L-1\}$, where $1\le L\le X$. The convergence
\begin{equation}\label{eq:r-clt}
 \frac{S_f(U,H)}{\sqrt{v_2(X,H)}}\convd\mathcal N(0,1)
\end{equation}
holds for almost all Rademacher realizations $f$ if and only if
\begin{equation}\label{eq:density-criterion}
 \frac{L}{H}\to\infty,\qquad \frac{|\mathcal T((X,X+L])|}{L}\to\frac{6}{\pi^2}.
\end{equation}
\end{theorem}

By Pandey's asymptotic formula~\cite[Theorem~1.1]{Pandey}, the second condition in \eqref{eq:density-criterion} is automatically satisfied for $L\ge X^{1/5-\eta_0}$, where $\eta_0>0$ is an absolute constant. Thus in this range $L/H\to\infty$ is necessary and sufficient in both theorems.

\noindent\textbf{Remark.} Both Gaussian limits also hold throughout the range $H\to\infty$, $H=o(X)$ when $U$ is chosen uniformly from $\{1,\ldots,X\}$, as in~\cite{PWX}. In particular, we can determine precisely when the normalization $\sqrt H$ in~\cite[Theorem~1.2]{PWX} leads to a standard complex Gaussian limit. This is the case if and only if
\[
 \frac{\log(X/H)}{\sqrt{\log\log X}}\longrightarrow\infty.
\]
We shall return to this point at the end of Section~\ref{sec:r-density}.

By \eqref{eq:normalization} we have $v_{\nu}(X,H)\sim c_{\nu}H$ if $\kappa\to\infty$, whereas for $\kappa\to0$ we have
\[
 \sqrt{v_{\nu}(X,H)}\sim\sqrt{c_{\nu}H}\,
 \frac{\sqrt{\log(X/H)}}{(\pi\log\log X)^{1/4}},\qquad \nu=1,2.
\]
In particular, $v_{\nu}(X,H)=o(H)$ when $\kappa\to0$.

In Theorem~\ref{th:path} of Section~\ref{sec:necessity} we also obtain a functional central limit theorem for the partial sums $S_f(u,\lfloor tH\rfloor)$, $0\le t\le R$, where $u\asymp X$ is prescribed and $R>0$ is fixed. In the Rademacher case we may have to pass to a subsequence of $X$.

\subsection{Outline of the proof}\label{sec:outline}

We first consider Theorem~\ref{th:steinhaus}. For each positive integer $u$, put
\[
 Y_u=\frac{S_f(u,H)}{\sqrt{v_1(X,H)}}.
\]
For $\xi=(\xi_1,\xi_2)\in\R^2$ and $z\in\C$, write $\langle \xi,z\rangle=\xi_1\operatorname{Re}z+\xi_2\operatorname{Im}z$. Suppose that $f$ is fixed. We can write the characteristic function of $Y_U$ as
\[
 \E_U e^{\ii\langle \xi,Y_U\rangle}
 =\frac1L\sum_{u=X}^{X+L-1}e^{\ii\langle \xi,Y_u\rangle}.
\]
For each fixed $\xi$ we wish to show that this average tends in probability with respect to $f$ to
\[
 \E e^{\ii(\xi_1N_1+\xi_2N_2)/\sqrt2}
 =e^{-\xi_1^2/4}e^{-\xi_2^2/4}=e^{-|\xi|^2/4}.
\]
In the Rademacher case we take $Y_u=S_f(u,H)/\sqrt{v_2(X,H)}$ and the corresponding limit is $e^{-\xi^2/2}$ for $\xi\in\R$.

One might try to use the method of moments as in~\cite[Theorem~1.6]{PWX}. We would then have to show, in particular, that the second absolute moment over $U$ tends to $1$ for almost all $f$. However, in the Steinhaus case orthogonality gives
\[
 \E_f\left(\frac1L\sum_{u=X}^{X+L-1}|Y_u|^2\right)
 =\frac{H}{v_1(X,H)}=\frac1{b(\kappa)}.
\]
When $\kappa\to0$ the last expression tends to infinity. Thus even for the second moment we cannot obtain an estimate in mean square of the form given in~\cite[equation~\mbox{(1--5)}]{PWX} throughout our range of $H$.

Therefore, we return to the empirical characteristic function considered above. Suppose that $L/H\to\infty$. We put $\phi(z)=e^{\ii\langle \xi,z\rangle}$, so that $|\phi(Y_u)|=1$ for every $u$. By~\cite[Theorem~1.1]{HSX} the expectation over $f$ of $L^{-1}\sum_u\phi(Y_u)$ tends to $e^{-|\xi|^2/4}$. Therefore, by Chebyshev's inequality, it suffices to show that
\[
 \operatorname{Var}_f\!\left(\frac1L\sum_{u=X}^{X+L-1}\phi(Y_u)\right)=o(1).
\]
On expanding the variance we have to consider pairs of short sums. Two consecutive sums have $H-1$ terms in common. However, there are at most $2LH$ pairs with $|u-w|<H$, so that their total contribution to the variance is $O(H/L)$. For the remaining pairs the two intervals are disjoint, but integers in them may have common prime factors and the distance between the intervals may be arbitrarily large compared with $H$.

Fortunately, we can avoid estimating all these covariances by a simple observation. Motivated by the classical $ab$-shift trick in analytic number theory, we introduce an $aH$-shift here. More precisely, for a fixed positive integer $K$, we replace $\phi(Y_u)$ by
\[
 \frac1K\sum_{a=0}^{K-1}\phi(Y_{u+aH}).
\]
Since $L/H\to\infty$, such a replacement introduces an error of only $O(KH/L)=o(1)$ after averaging over $u$. More importantly, the $K$ short intervals involved in the above average are pairwise disjoint. Thus, by the \mbox{Cauchy-Schwarz} inequality, we can reduce our problem to proving the joint convergence of a fixed number of normalized short sums to independent Gaussian random variables.

For each $u$ the $K$ normalized sums are successive increments of the same partial sum process. In order to obtain the desired joint convergence, it suffices to determine the limiting distribution of each increment and prove their asymptotic independence. We first consider the former. Suppose that $0\le s<t$ are fixed. We put $x=u+\lfloor sH\rfloor$ and $h=\lfloor tH\rfloor-\lfloor sH\rfloor$. Since $h/H\to t-s$, we have $v_1(x,h)/v_1(X,H)\to t-s$ by \eqref{eq:scale} below. Then by~\cite[Theorem~1.1]{HSX},
\[
 \frac{S_f(u,\lfloor tH\rfloor)-S_f(u,\lfloor sH\rfloor)}{\sqrt{v_1(X,H)}}
 =\sqrt{\frac{v_1(x,h)}{v_1(X,H)}}\,
   \frac{S_f(x,h)}{\sqrt{v_1(x,h)}}
 \convd \sqrt{t-s}\,\frac{N_1+\ii N_2}{\sqrt2}.
\]
The random variable on the right has the same distribution as the increment of a standard complex Brownian motion over $(s,t]$. On taking $s=a$ and $t=a+1$ we obtain $Y_{u+aH}$ on the left. Thus, to compare these $K$ sums with the successive unit increments of Brownian motion, it remains to prove their asymptotic independence.

We prove this in Lemma~\ref{lem:local}. Then for fixed $K$, on expanding the square and using $|\phi|=1$, we obtain uniformly for $X\le u<X+L$
\[
 \E_f\left|\frac1K\sum_{a=0}^{K-1}
       \bigl(\phi(Y_{u+aH})-e^{-|\xi|^2/4}\bigr)\right|^2
 =\frac{1-e^{-|\xi|^2/2}}{K}+o(1).
\]
Here the $K$ diagonal terms give the main term and each mixed term tends to zero. Since Lemma~\ref{lem:local} gives the joint convergence for each fixed $K$, we first let $X\to\infty$ and then let $K\to\infty$. This proves the sufficiency however slowly $L/H$ tends to infinity.

In the Rademacher case, suppose that $|\mathcal T((x,x+h])|/(c_2H)\to r$. We show that the corresponding increment converges in distribution to $\sqrt r\,N_1$. This accounts for the change of time in Theorem~\ref{th:path}. On averaging $|\mathcal T((u,u+H])|$ over $u$ we are led to the second condition in \eqref{eq:density-criterion}.

For the necessity of $L/H\to\infty$ in both theorems, suppose that $L\le CH$ for some fixed $C>0$ along a subsequence. All the $L$ sums are now increments of one path on $[0,C+1]$. To treat all these increments together we estimate the maximal partial sums and obtain Theorem~\ref{th:path}. It follows that the maximum of the absolute values of the normalized sums is bounded in probability along a further subsequence, whereas a Gaussian limit for almost all $f$ would force this maximum to tend to infinity in probability.

We mention two difficulties in the proof. In the Steinhaus case the estimates for a single interval give, by polarization, the real parts of the mixed terms in the quadratic variation. Since the coefficients of the interval sums may be complex, we also need the imaginary parts. Therefore, in Section~\ref{sec:increments} we replace $f(n)$ by $f(n)n^{\ii\tau}$, which is again a Steinhaus random multiplicative function. Taking $\tau=cu/H$ and comparing the terms of degree one in $c$ enables us to estimate the imaginary parts.

As for the maximal partial sums, even the second moment of a normalized sum may tend to infinity. In Section~\ref{sec:s-tightness} we truncate the normalized sum and apply the \mbox{Carleson-Hunt} inequality with different exponents to the two parts, using the fractional moment estimate \eqref{eq:caich} for the large values. In the Rademacher case we estimate conditional fourth moments. Since the number of intervals doubles at each stage of the dyadic subdivision, we seek a common upper bound for the conditional variances of all the intervals at a given stage, apart from individual errors. We obtain such a bound in Section~\ref{sec:r-tightness}. For the finer subdivisions we apply Bonami's inequality after restricting the number of large prime factors.

\section{Reduction of the moving interval problem}\label{sec:preliminaries}
\setlength{\abovedisplayskip}{6pt plus 2pt minus 2pt}
\setlength{\belowdisplayskip}{6pt plus 2pt minus 2pt}

\subsection{Empirical averages and local Gaussian limits}\label{sec:window-path}

Write $v=v_{\nu}(X,H)$, $S(I)=\sum_{n\in I}f(n)$ and $Y_u=S_f(u,H)/\sqrt v$. Let $G_1$ be a standard complex Gaussian and $G_2$ a standard real Gaussian. For fixed $f$ the distribution of $Y_U$ assigns mass $1/L$ to each of the values $Y_X,\ldots,Y_{X+L-1}$, counted with multiplicity. In particular, on taking
\[
 \phi_t(z)=
 \begin{cases}
  e^{\ii\langle t,z\rangle},&\nu=1,\quad t\in\R^2,\\
  e^{\ii tz},&\nu=2,\quad t\in\R,
 \end{cases}
\]
we obtain the characteristic function considered in the introduction. For the proof it will be convenient to work with a larger class of functions. Indeed, the argument for $\phi_t$ uses only its boundedness and continuity. We therefore take any bounded continuous complex-valued function $\phi$ on $\C$ or $\R$, according as $\nu=1$ or $2$, and put
\[
 M_X=M_X(f;\phi)=\E_U\phi(Y_U)
     =\frac1L\sum_{u=X}^{X+L-1}\phi(Y_u),\qquad m=\E\phi(G_{\nu}).
\]
Under the conditions of the corresponding theorem we wish to prove that
\[
 M_X\xrightarrow{\mathbb P_f}m.
\]

To see why we next consider the variance of $M_X$, put $\mu_X=\E_f M_X$. Then we have
\[
 M_X-m=(M_X-\mu_X)+(\mu_X-m).
\]
Since $\mu_X-m$ is deterministic and $\E_f(M_X-\mu_X)=0$, the mixed term vanishes on taking expectations. Thus by Chebyshev's inequality we have
\begin{align*}
 \varepsilon^2\Prob_f(|M_X-m|>\varepsilon)
 &\le \E_f|M_X-m|^2\\
 &=\E_f|M_X-\mu_X|^2
    +2\operatorname{Re}\!\left\{\overline{(\mu_X-m)}\,\E_f(M_X-\mu_X)\right\}
    +|\mu_X-m|^2\\
 &=\operatorname{Var}_f(M_X)+|\E_f M_X-m|^2.
\end{align*}
To estimate the second term we shall use the following observation. Suppose that $a\asymp X$ and $h/H\to d>0$. Then
\begin{equation}\label{eq:scale}
 \frac{v_{\nu}(a,h)}{v_{\nu}(X,H)}\to d.
\end{equation}
Indeed, $\log(a/h)=\log(X/H)+O(1)$ and $\log\log a\sim\log\log X$. Therefore, the ratio of the two arguments of $b$ in \eqref{eq:normalization} tends to one. By the monotonicity and concavity of $b$ and the fact that $b(0)=0$, we see that the same holds for the ratio of the corresponding values of $b$. Also $v\to\infty$, as $b(\kappa)\to1$ for $H\le\sqrt X$ and $b(\kappa)\gg1/\sqrt{\log\log X}$ otherwise.

In the Steinhaus case, by~\cite[Theorem~1.1]{HSX} and \eqref{eq:scale}, we have $Y_u\convd G_1$ with respect to $f$ for every deterministic choice of $u=u(X)\asymp X$. In particular, by choosing $u$ at which $|\E_f\phi(Y_u)-m|$ is largest, we obtain
\[
 |\E_fM_X-m|
 =\left|\frac1L\sum_{u=X}^{X+L-1}(\E_f\phi(Y_u)-m)\right|
 \le\max_{X\le u<X+L}|\E_f\phi(Y_u)-m|=o(1).
\]
As for the variance, observe that
\[
 Y_{u+1}-Y_u=\frac{f(u+H+1)-f(u+1)}{\sqrt v},\qquad
 |Y_{u+1}-Y_u|\le\frac{2}{\sqrt v}.
\]
Thus we cannot expect the covariance of two consecutive terms to be small. However, there are at most $2LH$ pairs with $|u-w|<H$, so that
\begin{align*}
 \operatorname{Var}_f(M_X)
 &=\frac1{L^2}\sum_{X\le u,w<X+L}\operatorname{Cov}_f(\phi(Y_u),\phi(Y_w))\\
 &=\frac1{L^2}\sum_{\substack{X\le u,w<X+L\\ |u-w|\ge H}}
      \operatorname{Cov}_f(\phi(Y_u),\phi(Y_w))
     +O_\phi\!\left(\frac HL\right).
\end{align*}
Here we take the complex conjugate in the second factor of the covariance. The error tends to zero if $L/H\to\infty$. It remains to deal with the disjoint intervals, whose separation in units of $H$ can be arbitrarily large.

Before doing so, we introduce notation which will allow us to treat both models together. In the Rademacher case orthogonality gives $\E_f|S_f(u,H)|^2=|\mathcal T((u,u+H])|$. We allow for the variation of this count with $u$ in our choice of the comparison Gaussian. Put
\[
 r_u=\begin{cases}
  1,& \nu=1,\\
  |\mathcal T((u,u+H])|/(c_2H),& \nu=2,
 \end{cases}
 \qquad m_u=\E\phi(\sqrt{r_u}\,G_{\nu}).
\]
For instance, for $\phi=\phi_t$ we have $m_u=e^{-|t|^2/4}$ if $\nu=1$ and $m_u=e^{-r_ut^2/2}$ if $\nu=2$. We shall subtract $m_u$ from $\phi(Y_u)$, even though $m_u$ need not equal $\E_f\phi(Y_u)$. On writing $\psi_u=\phi(Y_u)-m_u$ we obtain
\[
 M_X-m=\frac1L\sum_{u=X}^{X+L-1}\psi_u
          +\left(\frac1L\sum_{u=X}^{X+L-1}m_u-m\right).
\]
The second term is deterministic and vanishes in the Steinhaus case. We deal with it for Rademacher functions in Section~\ref{sec:r-density}.

To estimate the first term we fix a positive integer $K$ and average over the shifts $0,H,\ldots,(K-1)H$ as in Section~\ref{sec:outline}. For $0\le j<K$, on making the change of variable $w=u+jH$ in the second sum, we have
\begin{align*}
 \sum_{u=X}^{X+L-1}(\psi_u-\psi_{u+jH})
 &=\sum_{u=X}^{X+L-1}\psi_u-\sum_{u=X}^{X+L-1}\psi_{u+jH}\\
 &=\sum_{w=X}^{X+L-1}\psi_w-\sum_{w=X+jH}^{X+L+jH-1}\psi_w\\
 &=\sum_{w=X}^{X+jH-1}\psi_w-\sum_{w=X+L}^{X+L+jH-1}\psi_w.
\end{align*}
Since $|\psi_w|\le2\|\phi\|_\infty$, the two sums at the ends give
\[
 \left|\frac1L\sum_{u=X}^{X+L-1}(\psi_u-\psi_{u+jH})\right|
 \le\frac{2jH}{L}\sup_{w\ge X}|\psi_w|
 \le 4\|\phi\|_\infty\frac{jH}{L}.
\]
Then, putting $A_u=K^{-1}\sum_{j=0}^{K-1}\psi_{u+jH}$ and averaging over $j$, we obtain
\begin{equation}\label{eq:block-shift}
 \begin{aligned}
 M_X-\frac1L\sum_{u=X}^{X+L-1}m_u
 &=\frac1L\sum_{u=X}^{X+L-1}\psi_u\\
 &=\frac1K\sum_{j=0}^{K-1}\left\{\frac1L\sum_{u=X}^{X+L-1}\psi_{u+jH}
                 +O_\phi\!\left(\frac{jH}{L}\right)\right\}\\
 &=\frac1L\sum_{u=X}^{X+L-1}A_u+O_\phi\!\left(\frac{KH}{L}\right).
 \end{aligned}
\end{equation}

By the \mbox{Cauchy-Schwarz} inequality,
\[
 \E_f\left|\frac1L\sum_{u=X}^{X+L-1}A_u\right|^2
 \le\frac1L\sum_{u=X}^{X+L-1}\E_f|A_u|^2
 \le\max_{X\le u<X+L}\E_f|A_u|^2.
\]
Consequently, by \eqref{eq:block-shift},
\[
 \left\|M_X-\frac1L\sum_{u=X}^{X+L-1}m_u\right\|_{L^2(f)}
 \le\max_{X\le u<X+L}\big(\E_f|A_u|^2\big)^{1/2}
       +O_\phi\!\left(\frac{KH}{L}\right).
\]
We need no estimate for the correlation between $A_u$ and $A_w$. In fact, on expanding the square for a single $u$ we have
\[
 \E_f|A_u|^2
 =\frac1{K^2}\sum_{j=0}^{K-1}\E_f|\psi_{u+jH}|^2
 +\frac1{K^2}\sum_{\substack{0\le j,k<K\\j\ne k}}
           \E_f[\psi_{u+jH}\overline{\psi_{u+kH}}].
\]
The first sum, including the factor $K^{-2}$, is at most $4\|\phi\|_\infty^2/K$. For the second we need the joint distribution of the sums over the $K$ disjoint intervals $(u+jH,u+(j+1)H]$. We state the result for an arbitrary fixed partition since we shall also use it in the proof of Theorem~\ref{th:path}.

\begin{lemma}\label{lem:local}
Let $u=u(X)\asymp X$ be a deterministic integer and fix $0=t_0<t_1<\cdots<t_m=R$. Put $I_j=(u+\lfloor Ht_{j-1}\rfloor,u+\lfloor Ht_j\rfloor]$. In the Steinhaus model set $\lambda_j=t_j-t_{j-1}$. In the Rademacher model assume that $|\mathcal T(I_j)|/(c_2H)\to \lambda_j$. Then, with respect to $f$,
\[
 \left(\frac{S(I_j)}{\sqrt v}\right)_{j\le m}
       \convd \bigl(\sqrt{\lambda_j}\,Z_j\bigr)_{j\le m},
\]
where the $Z_j$ are independent standard complex Gaussians or independent standard real Gaussians, respectively.
\end{lemma}

The two cases of Lemma~\ref{lem:local} are proved in Sections~\ref{sec:increments} and~\ref{sec:r-increments}, respectively.

\begin{lemma}\label{lem:scan-average}
Suppose that Lemma~\ref{lem:local} holds in the model under consideration. If $L/H\to\infty$, then
\[
 M_X-\frac1L\sum_{u=X}^{X+L-1}m_u\to0
 \quad\text{in }L^2(f).
\]
\end{lemma}

\begin{proof}[\normalfont\bfseries Proof of Lemma~\ref{lem:scan-average}]
Suppose that $K$ is fixed. We take an integer $u=u(X)$ at which $\E_f|A_u|^2$ attains its maximum for $X\le u<X+L$. Then we can choose a subsequence of $X$ along which
\[
 \E_f|A_{u(X)}|^2\to
 \limsup_{X\to\infty}\sup_{X\le a<X+L}\E_f|A_a|^2.
\]
Since $0\le r_{u+jH}\le1/c_2$ and $K$ is fixed, we can choose a further subsequence along which $r_{u+jH}\to\lambda_{j+1}$ for every $0\le j<K$. Taking $t_j=j$ for $0\le j\le K$ in Lemma~\ref{lem:local}, we get
\[
 (Y_{u+jH})_{0\le j<K}\convd (Z'_j)_{0\le j<K},
 \qquad Z'_j=\sqrt{\lambda_{j+1}}\,Z_{j+1}.
\]
Moreover, $m_{u+jH}\to m'_j=\E\phi(Z'_j)$, which also holds when $\lambda_{j+1}=0$. For $j\ne k$, by the boundedness and continuity of $\phi$ and the independence of the limiting variables, we have
\begin{align*}
 \E_f[\psi_{u+jH}\overline{\psi_{u+kH}}]
 &\to \E[(\phi(Z'_j)-m'_j)\overline{(\phi(Z'_k)-m'_k)}]\\
 &=\E[\phi(Z'_j)-m'_j]\,\overline{\E[\phi(Z'_k)-m'_k]}=0.
\end{align*}
Each diagonal term tends to $\operatorname{Var}(\phi(Z'_j))\le\|\phi\|_\infty^2$. Therefore,
\[
 \limsup_{X\to\infty}\max_{X\le u<X+L}\E_f|A_u|^2
 =\frac1{K^2}\sum_{j=0}^{K-1}\operatorname{Var}(\phi(Z'_j))
 \le\frac{\|\phi\|_\infty^2}{K}.
\]
Since $KH/L\to0$ for fixed $K$, it follows that
\[
 \limsup_{X\to\infty}\left\|M_X-\frac1L\sum_{u=X}^{X+L-1}m_u\right\|_{L^2(f)}
 \le\frac{\|\phi\|_\infty}{\sqrt K}.
\]
Then we can complete the proof by letting $K\to\infty$.
\end{proof}

We explain here how the convergence $M_X(f;\phi)\convp\E\phi(G_{\nu})$ for every fixed $\phi$ gives the assertion for almost all $f$. For the prescribed sequences $H$ and $L$ we seek sets $\mathcal G_X$ of probability $1-o(1)$ such that the weak convergence holds for every choice $f_X\in\mathcal G_X$. Take a countable family $(\varphi_j)_{j\ge1}$ dense in the continuous functions of compact support in the uniform norm, and put $\gamma_j=\E\varphi_j(G_{\nu})$. For any fixed $k$ we have
\[
 \Prob_f\!\left(\max_{1\le j\le k}|M_X(f;\varphi_j)-\gamma_j|>1/k\right)
 \le\sum_{j=1}^k\Prob_f\!\left(|M_X(f;\varphi_j)-\gamma_j|>1/k\right)=o(1).
\]
Choose $k=k(X)\to\infty$ sufficiently slowly that the left-hand side still tends to zero and take $\mathcal G_X$ to be the complement of the event on the left. For any choice $f_X\in\mathcal G_X$, the convergence follows first for each $\varphi_j$ and then by uniform approximation for every continuous function of compact support. For a bounded continuous $\phi$ take a continuous function $\chi$ of compact support with $0\le\chi\le1$ and $\chi=1$ on a large ball. Applying the preceding convergence to $\phi\chi$ and $\chi$ and using $|\phi-\phi\chi|\le\|\phi\|_\infty(1-\chi)$, we obtain the result on letting the radius tend to infinity. Conversely, convergence for every such choice implies convergence in probability for each fixed $\phi$, since otherwise we could select a sequence violating the convergence on $\mathcal G_X$.

In the Steinhaus case $m_u=m$ for every $u$. Thus Lemma~\ref{lem:scan-average} gives the sufficiency in Theorem~\ref{th:steinhaus} as soon as we have proved Lemma~\ref{lem:local}.

\subsection{The square-free density condition}\label{sec:r-density}

For Rademacher functions we still have to determine when $L^{-1}\sum_u m_u$ tends to $m$. To see why the condition $L/H\to\infty$ alone does not suffice, take $H=m_0$ and $L=m_0^2$ with $m_0\to\infty$. For distinct primes $p_1,\ldots,p_{L+H}$ we may choose $X$ arbitrarily large with
\[
 X\equiv -j\pmod{p_j^2}\qquad(1\le j\le L+H)
\]
by the Chinese remainder theorem. Then all the sums under consideration vanish for every choice of the signs.

Suppose that $L/H\to\infty$. We first fix $y$ and count the residue classes modulo $\prod_{p\le y}p^2$ whose elements are not divisible by $p^2$ for any prime $p\le y$. Then we have
\[
 |\mathcal T((a,a+h])|\le h\prod_{p\le y}(1-p^{-2})+O_y(1).
\]
Letting first $h\to\infty$ and then $y\to\infty$, we get $|\mathcal T((a,a+h])|\le(c_2+o(1))h$ uniformly in $a$. In particular, $r_u\le1+o(1)$ uniformly in $u$. On interchanging the order of summation we obtain
\begin{equation}\label{eq:mean-clock}
 \begin{aligned}
 \frac1L\sum_{u=X}^{X+L-1}r_u
 &=\frac1{c_2HL}\sum_{u=X}^{X+L-1}\sum_{u<n\le u+H}\mu^2(n)\\
 &=\frac1{c_2HL}\sum_{X<n<X+L+H}\mu^2(n)
            \sum_{\substack{X\le u<X+L\\ n-H\le u<n}}1\\
 &=\frac1{c_2HL}\left(H\sum_{X<n\le X+L}\mu^2(n)+O(H^2)\right)\\
 &=\frac{|\mathcal T((X,X+L])|}{c_2L}+O(H/L).
 \end{aligned}
\end{equation}
Indeed, the inner sum equals $H$ for $X+H\le n\le X+L$ and is at most $H$ for the remaining $O(H)$ integers.

Suppose that the proportion of square-free integers in $(X,X+L]$ tends to $c_2$. Then by the uniform upper bound for $r_u$ and \eqref{eq:mean-clock},
\[
 \frac1L\sum_{u=X}^{X+L-1}|1-r_u|
 =1-\frac1L\sum_{u=X}^{X+L-1}r_u+o(1)=o(1).
\]
For the characteristic function this gives, for each fixed $t\in\R$,
\[
 \left|\frac1L\sum_{u=X}^{X+L-1}e^{-t^2r_u/2}-e^{-t^2/2}\right|
 \le\frac{t^2}{2L}\sum_{u=X}^{X+L-1}|r_u-1|=o(1).
\]
More generally, put $g(a)=\E\phi(\sqrt a\,G_2)$. For any $\delta>0$,
\[
 \left|\frac1L\sum_{u=X}^{X+L-1}m_u-m\right|
 \le \sup_{\substack{0\le a\le2\\|a-1|\le\delta}}|g(a)-g(1)|
    +\frac{2\|\phi\|_\infty}{\delta L}\sum_{u=X}^{X+L-1}|r_u-1|.
\]
Since $g$ is continuous at $1$, letting first $X\to\infty$ and then $\delta\to0^+$ gives the desired convergence. This proves the sufficiency in Theorem~\ref{th:rademacher} subject to Lemma~\ref{lem:local}, by Lemma~\ref{lem:scan-average} and the argument following its proof.

Conversely, still assuming $L/H\to\infty$, suppose that \eqref{eq:r-clt} holds for almost all $f$. Taking the real part of $\phi_1(x)=e^{\ii x}$, that is, $\phi(x)=\cos x$, we get from Lemma~\ref{lem:scan-average}
\[
 \frac1L\sum_{u=X}^{X+L-1}e^{-r_u/2}
 =\frac1L\sum_{u=X}^{X+L-1}m_u\to e^{-1/2}.
\]
By convexity, $e^{-a/2}\ge e^{-1/2}(1+(1-a)/2)$. Therefore,
\[
 1\le\liminf_{X\to\infty}\frac1L\sum_{u=X}^{X+L-1}r_u
 \le\limsup_{X\to\infty}\frac1L\sum_{u=X}^{X+L-1}r_u\le1,
\]
where we used $r_u\le1+o(1)$ in the last inequality. The density condition now follows from \eqref{eq:mean-clock}.

\noindent\textbf{Remark.} For $U$ uniform on $\{1,\ldots,X\}$ as in~\cite{PWX}, first restrict the average to $[\epsilon X,X]$ for fixed $0<\epsilon<1$. The proof of Lemma~\ref{lem:scan-average} applies since all these starting points are comparable to $X$, and their square-free density is $c_2+o(1)$ by~\cite[Theorem~333]{HW}. The restriction changes the original average by at most $2\epsilon\|\phi\|_\infty$, so we may let $\epsilon\to0^+$. In particular, since $\sqrt{v_1(X,H)/H}=\sqrt{b(\kappa)}$, the conclusion of~\cite[Theorem~1.2]{PWX} with normalization $\sqrt H$ holds exactly when $\kappa\to\infty$.

\subsection{Necessity of the window condition and functional convergence}\label{sec:necessity}

So far we have needed only the joint distribution of a fixed number of sums over disjoint intervals. We now consider the necessity of $L/H\to\infty$ in both theorems. Suppose that $L\le CH$ for some fixed $C>0$ along a subsequence of $X$. We shall estimate the maximum over \emph{all} the $L$ starting points.

For $u\asymp X$ put
\[
 W_{u,X}\!\left(\frac{k+\theta}{H}\right)
 =\frac{1}{\sqrt v}\left(\sum_{u<n\le u+k} f(n)
                            +\theta f(u+k+1)\right),
 \qquad k\ge0,\quad 0\le\theta\le1.
\]
Here $k$ is an integer, so that $W_{u,X}$ is obtained by linear interpolation between successive times $k/H$. For $0\le j<L$ we have
\begin{equation}\label{eq:path-shift}
 \begin{aligned}
 Y_{X+j}
 &=\frac1{\sqrt v}\sum_{X+j<n\le X+j+H}f(n)\\
 &=\frac1{\sqrt v}\left(\sum_{X<n\le X+j+H}f(n)-\sum_{X<n\le X+j}f(n)\right)\\
 &=W_{X,X}(j/H+1)-W_{X,X}(j/H).
 \end{aligned}
\end{equation}
Consequently,
\[
 \max_{0\le j<L}|Y_{X+j}|\le 2\sup_{0\le t\le C+1}|W_{X,X}(t)|.
\]
For our present purpose it suffices to show that the right-hand side is bounded in probability along a further subsequence. In fact we obtain a functional central limit theorem for the whole path on any fixed time interval.

Let $B_1$ and $B_2$ denote standard complex and standard real Brownian motion, respectively. We take $B_1=(\beta_1+\mathrm{i}\beta_2)/\sqrt2$, where $\beta_1$ and $\beta_2$ are independent standard real Brownian motions, so that $\E|B_1(t)|^2=t$.

Let $\mathbb K_1=\C$ and $\mathbb K_2=\R$. For $R>0$ we denote by $C([0,R],\mathbb K_{\nu})$ the space of continuous functions from $[0,R]$ to $\mathbb K_{\nu}$, equipped with the uniform norm $\|g\|_\infty=\sup_{0\le t\le R}|g(t)|$.

For Steinhaus functions put $F_{u,X}(t)=t$. For Rademacher functions define $F_{u,X}$ by linear interpolation from the values
\[
 F_{u,X}(k/H)=\frac{|\mathcal T((u,u+k])|}{c_2H}.
\]
In particular, $F_{u,X}(1)=r_u$. In both models $F_{u,X}$ is nondecreasing, vanishes at zero and has Lipschitz constant at most $1/c_2$.

\begin{theorem}\label{th:path}
Fix $R>0$ and let $u=u(X)\asymp X$ be a deterministic integer. Suppose that along a sequence of values of $X$ tending to infinity, $F_{u,X}$ converges uniformly to $F$ on $[0,R]$. Then along the same sequence, with respect to $f$,
\[
 W_{u,X}\convd B_{\nu}\circ F
\]
in $C([0,R],\mathbb K_{\nu})$, where $(B_{\nu}\circ F)(t)=B_{\nu}(F(t))$.
\end{theorem}

\noindent\textbf{Remark.} Taking $R=1$ and evaluating the path at $t=1$ gives the fixed starting point limit $\sqrt{F(1)}G_{\nu}$. More generally, the limiting increments over disjoint intervals $(s,t]$ are independent and have the distributions of $\sqrt{F(t)-F(s)}G_{\nu}$. In the Steinhaus case $F(t)=t$. The same holds in the Rademacher case if $H\ge X^{1/5-\eta_0}$, by applying Pandey's asymptotic formula~\cite[Theorem~1.1]{Pandey} at each fixed positive multiple of $H$ and decreasing $\eta_0$ if necessary. The common Lipschitz bound then gives uniform convergence.

For smaller $H$ the functions $F_{u,X}$ need not have a common limit. Nevertheless, for any given $u=u(X)\asymp X$ we have
\[
 0\le F_{u,X}(t)\le R/c_2,\qquad
 |F_{u,X}(t)-F_{u,X}(s)|\le |t-s|/c_2
 \quad(0\le s,t\le R).
\]
Thus the family is uniformly bounded and equicontinuous. By the \mbox{Arzel\`a-Ascoli} theorem~\cite[Theorem~7.25]{Rudin}, from any sequence of values of $X$ tending to infinity we can select a subsequence $(X_j)$ such that
\[
 \sup_{0\le t\le R}|F_{u(X_j),X_j}(t)-F(t)|\to0,
\]
where $H=H(X_j)$ and the nondecreasing function $F$ may depend on the subsequence.

We apply this observation with $u=X$ and $R=C+1$ to the subsequence on which $L\le CH$. Along the resulting further subsequence, Theorem~\ref{th:path} and the continuous mapping theorem~\cite[Theorem~2.7]{Billingsley} give
\[
 \sup_{0\le t\le C+1}|W_{X,X}(t)|
 \convd \sup_{0\le t\le C+1}|B_{\nu}(F(t))|.
\]
The limit is finite almost surely by continuity. We can therefore choose a fixed $A>0$ so large that, for all sufficiently large $X$ on this subsequence,
\[
 \Prob_f\!\left(\max_{0\le j<L}|Y_{X+j}|\le A\right)\ge\tfrac12.
\]
Taking $\phi_A(z)=\min\{1,\max\{0,|z|-A\}\}$, we obtain
\[
 \Prob_f\big(M_X(f;\phi_A)=0\big)\ge\tfrac12.
\]
On the other hand, the asserted Gaussian limit for almost all $f$ would give $M_X(f;\phi_A)\convp\E\phi_A(G_{\nu})>0$. This contradiction proves the necessity of $L/H\to\infty$.

\subsection{Reduction to maximal partial sums}\label{sec:path-completion}

It remains to prove Lemma~\ref{lem:local} and Theorem~\ref{th:path}. We first explain how to pass from the joint convergence in the lemma to convergence of the paths. For $t_j=jR/N$, $0\le j\le N$, let $w^{[N]}$ denote the polygonal line joining the successive points $(t_j,w(t_j))$.

\begin{lemma}\label{lem:path-criterion}
Under the hypotheses of Theorem~\ref{th:path}, suppose the increment limit in Lemma~\ref{lem:local} holds for every fixed uniform partition. If, for every $\varepsilon>0$,
\begin{equation}\label{eq:grid-error}
 \lim_{N\to\infty}\limsup_{X\to\infty}
 \Prob\!\left(\|W_{u,X}-W_{u,X}^{[N]}\|_\infty>\varepsilon\right)=0,
\end{equation}
then $W_{u,X}\convd B_{\nu}\circ F$. It also suffices to let $N$ run through the powers of two in both hypotheses.
\end{lemma}

\begin{proof}[\normalfont\bfseries Proof of Lemma~\ref{lem:path-criterion}]
Write $W=W_{u,X}$ and $B=B_{\nu}\circ F$. Let $\Phi$ be a bounded real-valued function on the path space with $|\Phi(w)-\Phi(z)|\le C_\Phi\|w-z\|_\infty$. It suffices to show that $\E_f\Phi(W)\to\E_B\Phi(B)$, where $\E_B$ denotes expectation with respect to Brownian motion. Indeed, for a nonempty closed set $A$ in the path space the functions $\max\{0,1-k\,\mathrm{dist}(w,A)\}$ decrease to $\ind_A(w)$, so that the assertion follows from the portmanteau theorem~\cite[Theorem~2.1]{Billingsley}.

On inserting the two polygonal lines we obtain
\begin{align*}
 \big|\E_f\Phi(W)-\E_B\Phi(B)\big|
 &\le \big|\E_f\Phi(W)-\E_f\Phi(W^{[N]})\big|\\
 &\quad+\big|\E_f\Phi(W^{[N]})-\E_B\Phi(B^{[N]})\big|\\
 &\quad+\big|\E_B\Phi(B^{[N]})-\E_B\Phi(B)\big|.
\end{align*}
We consider the middle term first. For fixed $N$ take $m=N$ in Lemma~\ref{lem:local} and let $I_j$ be the corresponding intervals. In the Rademacher case the linear interpolation gives
\[
 \frac{|\mathcal T(I_j)|}{c_2H}
 =F_{u,X}(t_j)-F_{u,X}(t_{j-1})+O(H^{-1})
 \to F(t_j)-F(t_{j-1}).
\]
Thus $\lambda_j=F(t_j)-F(t_{j-1})$ in both cases. Since the interpolation at each division point contributes at most $v^{-1/2}$, we have
\begin{align*}
 \bigl(W_{u,X}(t_j)\bigr)_{1\le j\le m}
 &=\left(\frac{1}{\sqrt v}\sum_{k=1}^j S(I_k)
                   +O(v^{-1/2})\right)_{1\le j\le m}\\
 &\convd\left(\sum_{k=1}^j\sqrt{\lambda_k}\,Z_k\right)_{1\le j\le m}
 \overset{\mathrm d}{=}\bigl(B_{\nu}(F(t_j))\bigr)_{1\le j\le m}.
\end{align*}
The last equality in distribution follows from the independence of the increments of Brownian motion. Since interpolation is a continuous function of the values at the division points, the middle term tends to zero as $X\to\infty$ for fixed $N$. The last term tends to zero as $N\to\infty$ by continuity of the paths of $B$ and bounded convergence. For the first term we have, for any $\varepsilon>0$,
\[
 |\E_f\Phi(W)-\E_f\Phi(W^{[N]})|
 \le C_\Phi\varepsilon+2\|\Phi\|_\infty
       \Prob_f(\|W-W^{[N]}\|_\infty>\varepsilon).
\]
Therefore, by letting first $X\to\infty$ and then $N\to\infty$ through powers of two, we obtain from \eqref{eq:grid-error}
\[
 \limsup_{X\to\infty}|\E_f\Phi(W)-\E_B\Phi(B)|\le C_\Phi\varepsilon.
\]
The result follows on letting $\varepsilon\to0^+$.
\end{proof}

To prove \eqref{eq:grid-error}, put $a_j=u+\lfloor Ht_{j-1}\rfloor$ and $b_j=u+\lceil Ht_j\rceil$ for $1\le j\le N$. On $[t_{j-1},t_j]$ subtract $W_{u,X}((a_j-u)/H)$ from both $W_{u,X}(t)$ and $W_{u,X}^{[N]}(t)$. Each difference is a convex combination of normalized partial sums starting at $a_j$. Hence
\begin{align*}
 \|W_{u,X}-W_{u,X}^{[N]}\|_\infty
 &=\max_{1\le j\le N}\sup_{t_{j-1}\le t\le t_j}
       |W_{u,X}(t)-W_{u,X}^{[N]}(t)|\\
 &\le \frac{2}{\sqrt v}\max_{1\le j\le N}\max_{a_j\le k\le b_j}
                       \left|\sum_{a_j<n\le k} f(n)\right|.
\end{align*}
Here it is important to retain the factor $\sqrt v$, which may be of smaller order than $\sqrt H$. We estimate the right-hand side in Sections~\ref{sec:s-tightness} and~\ref{sec:r-tightness}.

\medskip
\noindent\emph{The martingale differences.} In the proof of Lemma~\ref{lem:local} for $H>H_0=X/(\log X)^{9/20}$, we classify the integers in $I$ according to their largest prime factor $P(n)$, where $P(1)=1$. Denote by $\E_{p^-}$ conditional expectation given the values of $f$ at primes less than $p$. For $I=(a,a+h]$ we put
\[
 D_p(I)=\sum_{\substack{n\in I\\P(n)=p}}f(n),\qquad
 B_p(I)=\E_{p^-}|D_p(I)|^2,\qquad v_I=v_{\nu}(a,h).
\]
In each nonzero term of $D_p(I)$ the exponent of $f(p)$ is positive, and in the Rademacher case it is equal to one. Therefore, on revealing the values of $f$ at the primes in increasing order, we have $\E_{p^-}D_p(I)=0$. To apply the martingale central limit theorem we need to estimate the sum of the conditional variances and verify the conditional Lindeberg condition. We also estimate $\sum_p|D_p(I)|^2$, since by polarization we can then determine the real parts of the mixed terms for two intervals. For $a\asymp X$, $h\asymp H$ and $H>H_0$, we shall prove the following estimates for any fixed $\eta>0$.
\begin{equation}\label{eq:fdd-one}
 \frac{\sum_p |D_p(I)|^2}{v_I}\convp1,\qquad \frac{\sum_p B_p(I)}{v_I}\convp1,\qquad \frac1{v_I}\sum_p\E_{p^-}\! \left[|D_p(I)|^2\ind_{\{|D_p(I)|>\eta\sqrt{v_I}\}}\right]\convp0 .
\end{equation}
For a linear combination of interval sums the first two estimates in \eqref{eq:fdd-one} give the diagonal terms. We shall estimate the mixed terms separately in the two models.

\section{The Steinhaus model}\label{sec:steinhaus}
\setlength{\abovedisplayskip}{4pt plus 2pt minus 1pt}
\setlength{\belowdisplayskip}{4pt plus 2pt minus 1pt}

\subsection{Joint limits on a fixed grid}\label{sec:increments}

Put $v=v_1(X,H)$. We regard the vector in Lemma~\ref{lem:local} as a vector in $\R^{2m}$ by taking the real and imaginary parts of its coordinates. By the \mbox{Cram\'er-Wold} theorem~\cite[Theorem~29.4]{BillingsleyPM}, it suffices to prove convergence in distribution for every fixed real linear combination of these $2m$ coordinates. Since $\operatorname{Re}((a-\mathrm{i}b)z)=a\operatorname{Re}z+b\operatorname{Im}z$ for $a,b\in\R$, we need only show that for any fixed $b_1,\ldots,b_m\in\C$,
\[
 \sqrt{\frac{2}{v}}\,\operatorname{Re}\sum_{j=1}^m b_j S(I_j)
      \convd N\Bigl(0,\sum_{j=1}^m |b_j|^2(t_j-t_{j-1})\Bigr).
\]
Here the factor $\sqrt2$ occurs since the real and imaginary parts of a standard complex Gaussian each have variance $1/2$.

Put $H_0=X/(\log X)^{9/20}$. We take $9/20$ since $2\log 2-1<9/20<1/2$. For $H\le H_0$ we have $v\sim H$ and may apply the counting argument of Soundararajan and Xu with a different weight on each interval. For $H>H_0$ we shall deduce the estimates for the mixed terms from those of Harper, Soundararajan and Xu for a single interval.

\textbf{Case 1.} Suppose that $H\le H_0$. We apply the weighted central limit theorem of Soundararajan and Xu~\cite[Theorem~3.1]{SX}, for which we carry out the truncation on the whole interval $J=\bigcup_j I_j$. This allows us to count the solutions of $n_1n_2=n_3n_4$ even when the four integers lie in different intervals. Since $|J|\asymp H$ and $9/20>2\log 2-1$, by~\cite[Proposition~4.1]{SX} we can remove $o(H)$ integers from $J$ so that among the remaining integers, forming a set $T$, there are only $o(H^2)$ solutions of this equation apart from the two obvious pairings. Moreover, writing $h_p=\#\{n\in T:P(n)=p\}$, we have $\max_p h_p=o(H)$ by~\cite[Lemma~3.3]{SX}, whence $\sum_p h_p^2=o(H^2)$.

We attach the weight $b_j$ to each $n\in I_j\cap T$. The sum of the squares of the absolute values of these weights is $V=\sum_j |b_j|^2\#(I_j\cap T)$, so that $V/v\to\sum_j|b_j|^2(t_j-t_{j-1})$. We may clearly suppose that some $b_j\ne0$, in which case $V\asymp H$.

As for the off-diagonal sum, we need only consider the pairing obtained by interchanging the two factors. Since the two integers in this pairing have the same largest prime factor, the contribution arising from such a pairing is $O_b(\sum_p h_p^2)$. In the calculation of the fourth moment, all four integers have the same largest prime factor, in which case the above estimation applies to both pairings. By the choice of $T$, the total contribution of the remaining terms is $o_b(H^2)$ in either sum.

Therefore, by applying the above weighted central limit theorem, we obtain the convergence in distribution of the weighted sum over $T$ divided by $\sqrt V$ to a standard complex Gaussian random variable. On the other hand, by orthogonality the mean square of the sum over the omitted integers is at most $\max_j|b_j|^2\#(J\setminus T)=o(H)$. Then we can obtain the desired result by restoring these terms and taking real parts.

\textbf{Case 2.} Suppose that $H>H_0$. We first consider the proof of \eqref{eq:fdd-one} for a single interval $I=(a,a+h]$, where $a\asymp X$ and $h\asymp H$. In order to apply the results in~\cite{HSX}, we take $x=a+1$ and $y=h-1$, so that the integers belonging to $[x,x+y]$ are just those belonging to $I$. In view of $9/20<1/2$, we have $y/(x/\sqrt{\log x})\to\infty$ and $y=o(x)$.

Put $z=x^{1/\log\log\log x}$ and denote by $\E_z$ the conditional expectation given the values of $f$ at primes not exceeding $z$. We first deal with the contribution of the primes $p>z$. For $m>1$ all of whose prime factors exceed $z$, we put
\[
 A_m=\sum_{\substack{ms\in I\\P(s)\le z}}f(s),\qquad
 W_z=\sum_m |A_m|^2,\qquad T_z=\sum_{p>z}|D_p(I)|^2 .
\]
According to the unique decomposition of each integer in $I$ into its $z$-smooth part and the remaining factor $m$, we have $D_p(I)=\sum_{P(m)=p}A_mf(m)$ for $p>z$, where the summation over $m$ is subject to the above restriction. Then by orthogonality we obtain $\E_z T_z=W_z$. Moreover, on expanding $\E_z|T_z-W_z|^2$ and making use of orthogonality again, we need only consider the quadruples satisfying
\[
 m_1m_2=m_3m_4,\quad m_1\ne m_3,\quad m_2\ne m_4,\quad
 P(m_1)=P(m_3),\quad P(m_2)=P(m_4).
\]
The weight corresponding to each of the above quadruples is $A_{m_1}A_{m_2}\overline{A_{m_3}A_{m_4}}$. Thus the sum so obtained is just the one in~\cite[(4.1)]{HSX}. As for the estimation of $\sum_{p>z}\E_z|D_p(I)|^4$, we have to include the diagonal terms and require that the largest prime factors of all four integers be equal, which gives the sum in~\cite[(4.2)]{HSX}. Therefore, with probability $1-o(1)$ we have
\[
 \E_z|T_z-W_z|^2\ll\frac{W_z^2}{(\log\log z)^{1/5}},
 \qquad \sum_{p>z}\E_z|D_p(I)|^4\ll\frac{W_z^2}{\sqrt z}.
\]
Combining the first estimate with $W_z/v_I\convp1$ given in~\cite[(4.3) and (1.2)]{HSX} and applying Chebyshev's inequality conditionally on the values of $f$ at the small primes, we get $T_z/v_I\convp1$.

Next we consider the sum of the conditional variances $B_p(I)$. Since the random variables $|D_p(I)|^2-B_p(I)$, $p>z$, form a martingale difference sequence, by conditional orthogonality we obtain
\[
 \E_z\left|T_z-\sum_{p>z}B_p(I)\right|^2
 \le \sum_{p>z}\E_z|D_p(I)|^4
 =\E_z\sum_{p>z}\E_{p^-}|D_p(I)|^4
 =\op(v_I^2).
\]
Therefore, we have $v_I^{-1}\sum_{p>z}B_p(I)\convp1$ and $\sum_{p>z}\E_{p^-}|D_p(I)|^4=\op(v_I^2)$. Here we have made use of the fact that for any nonnegative random variable $Y$ and $\eta,\delta>0$,
\[
 \Prob(Y>\eta)\le\Prob(\E_zY>\delta)+\frac{\delta}{\eta}.
\]

As for the primes $p\le z$, the expectations of the two sums of squares are both equal to the number of $z$-smooth integers in $I$, which is $o(v_I)$ by~\cite[\S\,2]{HSX}. Combining the above estimates, we obtain the first two assertions of \eqref{eq:fdd-one}. To prove the last one, we need only observe that the left-hand side is bounded by
\[
 \frac1{v_I}\sum_{p\le z}B_p(I)
   +\frac1{\eta^2v_I^2}\sum_{p>z}\E_{p^-}|D_p(I)|^4.
\]
The cutoff $z$ may vary with $I$ since the sums in \eqref{eq:fdd-one} run over all primes.

\medskip
\noindent\emph{Mixed terms in the quadratic variation.} Put $J_j=(t_{j-1},t_j]$ and $x_n=(n-u)/H$, so that $n\in I_j$ if and only if $x_n\in J_j$. For functions $g,k$ on $[0,R]$ write
\[
 d_p(g)=v^{-1/2}\sum_{\substack{0<x_n\le R\\P(n)=p}}g(x_n)f(n),
 \qquad
 \Gamma_X(g,k)=\sum_p d_p(g)\overline{d_p(k)}.
\]
For the linear combination at the beginning of this section we take $g=\sum_j b_j\ind_{J_j}$. Then
\begin{align*}
 \sum_p |d_p(g)|^2
 &=\frac1v\sum_p\left|\sum_{j=1}^m b_j D_p(I_j)\right|^2\\
 &=\sum_{j=1}^m |b_j|^2\Gamma_X(\ind_{J_j},\ind_{J_j})
 +2\sum_{j<k}\operatorname{Re}\big\{b_j\overline{b_k}
                         \Gamma_X(\ind_{J_j},\ind_{J_k})\big\}.
\end{align*}
By \eqref{eq:fdd-one} and \eqref{eq:scale}, the first sum tends in probability to $\sum_j|b_j|^2(t_j-t_{j-1})$. Thus, to deal with the second sum, it suffices to show that
\[
 \Gamma_X(\ind_{J_j},\ind_{J_k})\convp0\qquad(j\ne k).
\]
Since the coefficients $b_j$ may be complex, we have to consider both the real and imaginary parts. We first consider the real part. Put $e_s=\ind_{(0,s]}$. Then for $0\le s\le t\le R$ we have
\begin{align*}
 2\operatorname{Re}\Gamma_X(e_s,e_t)
 &=\Gamma_X(e_s,e_s)+\Gamma_X(e_t,e_t)
        -\Gamma_X(e_t-e_s,e_t-e_s)\\
 &\convp s+t-(t-s)=2s,
\end{align*}
where we have applied \eqref{eq:fdd-one} and \eqref{eq:scale} to each of the nonempty intervals. Since $\ind_{(a,b]}=e_b-e_a$, by taking real linear combinations of the above functions we obtain
\begin{equation}\label{eq:fdd-real}
 \operatorname{Re}\Gamma_X(g,k)\convp \int_0^R g(t)k(t)\,dt
 \qquad(g,k\ \text{real step functions}).
\end{equation}

Since $J_j$ and $J_k$ are disjoint for $j\ne k$, the integral in \eqref{eq:fdd-real} vanishes for their indicator functions. It remains to show that
\[
 \operatorname{Im}\Gamma_X(\ind_{J_j},\ind_{J_k})\convp0\qquad(j\ne k).
\]
For the imaginary part the corresponding polarization identity is
\[
 2\operatorname{Im}\Gamma_X(e_s,e_t)
 =\sum_p|d_p(e_s)+\ii d_p(e_t)|^2-\sum_p|d_p(e_s)|^2-\sum_p|d_p(e_t)|^2.
\]
When $0<s<t$, the weight in the first sum takes the values $1+\ii$ and $\ii$ on $(0,s]$ and $(s,t]$, respectively. Thus we cannot apply \eqref{eq:fdd-one} directly to this sum. We make use of the fact that for any real number $\tau$, $n\mapsto f(n)n^{\mathrm{i}\tau}$ is still a Steinhaus random multiplicative function. Since $n=u+Hx_n$, we have
\[
 n^{\ii\tau} =u^{\ii\tau}\left(1+\frac{Hx_n}{u}\right)^{\ii\tau} =u^{\ii\tau}\exp\left\{\ii\tau\log\left(1+\frac{Hx_n}{u}\right)\right\}.
\]
We wish to obtain a weight close to $e^{\ii ct}$, since its term of degree one in $c$ will enable us to estimate the imaginary part. Now for $0\le t\le R$ we have
\[
 \log\left(1+\frac{Ht}{u}\right)=\frac{Ht}{u}+O_R\left(\frac{H^2}{u^2}\right).
\]
Therefore, for fixed $c\in\R$ we take $\tau=cu/H$ and put
\[
 \ell_X(t)=\frac uH\log(1+tH/u),\qquad w(t)=e^{\ii c\ell_X(t)}.
\]
Then $n^{\ii\tau}=u^{\ii\tau}w(x_n)$ and $\ell_X\to t$ in $C^1[0,R]$, since $\ell_X'(t)=(1+tH/u)^{-1}$. On replacing $f(n)$ by $f(n)n^{\ii\tau}$ in the definition of $\Gamma_X(g,k)$, the factor $u^{\ii\tau}$ cancels with its conjugate. Hence
\[
 \Gamma_X(wg,wk)\ \stackrel{\mathrm d}{=}\ \Gamma_X(g,k).
\]

In order to make use of the above equality in distribution, we first extend \eqref{eq:fdd-real} to real piecewise $C^1$ functions and give an estimate which will also be used in dealing with the remainder term in the expansion of $w$. Taking $q=r/2$ in~\cite[Theorem~1.1]{Caich}, where $1<r<2$, we have
\begin{equation}\label{eq:caich}
 \|S((a,a+h])\|_r
 \ll_r \left[h\min\left\{1,
 \frac{\log(a/h)+1/(1-r/2)}{\sqrt{\log\log a}}\right\}\right]^{1/2}.
\end{equation}
Suppose that $J$ is a subinterval of $[0,R]$ of length not exceeding $\delta$. We can replace $h$ on the right-hand side of \eqref{eq:caich} by $\delta H+1$, since both $h$ and $h(\log(a/h)+1/(1-r/2))$ are increasing functions of $h$ in the range under consideration. For intervals containing a bounded number of integers we use orthogonality. To pass from the interval sum to the square function, we divide by $\sqrt v$ and apply Burkholder's square-function inequality~\cite[Theorem~3.1]{Burkholder}. Thus
\[
 \limsup_{X\to\infty}\sup_{\substack{J\subseteq[0,R]\\|J|\le\delta}}\|(d_p(\ind_J))_p\|_{L^r(\ell^2)}
 \ll_r\limsup_{X\to\infty}\sup_{\substack{J\subseteq[0,R]\\|J|\le\delta}}
 \frac{\|S(\{n:x_n\in J\})\|_r}{\sqrt v}\ll_r\sqrt\delta ,
\]
where in the last estimate we used $\log(X/(\delta H+1))\sim\log(X/H)$ for fixed $\delta>0$.

We take a partition of $[0,R]$ with mesh at most $\delta$ such that $g$ is continuously differentiable on each open subinterval $(a,b)$ of the partition. Denote by $g_\delta$ the step function which takes the value $g(a+)$ on $(a,b)$ and agrees with $g$ at the division points. For the estimation of the error arising from the replacement of $g$ by $g_\delta$, we write
\[
 g(t)-g(a+)=\int_a^b g'(s)\ind_{(s,b]}(t)\,ds
 \qquad(a<t<b).
\]
Then by Minkowski's inequality and the above estimate for the indicator function of an interval, we obtain
\[
 \limsup_{X\to\infty}
 \big\|(d_p(g-g_\delta))_p\big\|_{L^r(\ell^2)}
 \ll_r\sqrt\delta\int_0^R |g'(s)|\,ds .
\]
For a fixed partition the contribution of the finitely many division points to the norm is only $O(v^{-1/2})$, with the implied constant depending on the partition and the bound for the weight. Therefore, by applying the \mbox{Cauchy-Schwarz} inequality in $\Gamma_X$ and letting $\delta\to0^+$, we can extend \eqref{eq:fdd-real} to real piecewise $C^1$ functions. As for the case where the weight depends on $X$, by using the same method on a fixed partition we obtain
\[
 \limsup_{X\to\infty}\|(d_p(g_X))_p\|_{L^r(\ell^2)}
 \ll_{r,R}\limsup_{X\to\infty}
       \bigl(\|g_X\|_\infty+\operatorname{TV}(g_X)\bigr)
\]
for any deterministic piecewise $C^1$ weight $g_X$ on this partition, where $\operatorname{TV}$ denotes the total variation. In the case of a complex weight we apply the above estimation to its real and imaginary parts separately.

We first take $g$ and $k$ to be polynomials with real coefficients. The reason for this choice is that, in estimating the imaginary part, we shall be able to transfer one factor $t$ at a time from one argument of $\Gamma_X$ to the other. For fixed $c$, by \eqref{eq:fdd-real} and the equality in distribution above, both $\operatorname{Re}\Gamma_X(g,k)$ and $\operatorname{Re}\Gamma_X(wg,wk)$ tend in probability to $\int_0^R g(t)k(t)\,dt$. Hence
\[
 \operatorname{Re}\{\Gamma_X(wg,wk)-\Gamma_X(g,k)\}=\op(1).
\]
We next consider the terms of degree one in $c$. Since $w=1+\ii c\ell_X+O_{C^1}(c^2)$ for $|c|\le1$, conjugation in the second argument gives
\begin{align*}
 \Gamma_X(wg,wk)
 &=\Gamma_X(g,k)+\ii c\,\Gamma_X(\ell_X g,k)
                  -\ii c\,\Gamma_X(g,\ell_X k)+c^2O_{\Prob}(1)\\
 &=\Gamma_X(g,k)+\ii c\{\Gamma_X(tg,k)-\Gamma_X(g,tk)\}
                  +c\,\op(1)+c^2O_{\Prob}(1).
\end{align*}
Here we used the preceding norm estimate and $\ell_X\to t$ in $C^1[0,R]$. In particular the coefficient of $c^2$ is bounded in probability uniformly for $|c|\le1$. Taking real parts, we obtain
\[
 \operatorname{Re}\{\Gamma_X(wg,wk)-\Gamma_X(g,k)\} =-c\{\operatorname{Im}\Gamma_X(tg,k)-\operatorname{Im}\Gamma_X(g,tk)\} +c\,\op(1)+c^2O_{\Prob}(1).
\]
For $0<|c|\le1$ we divide by $-c$ and let $X\to\infty$ with $c$ fixed. Then by letting $c\to0$ we obtain
\[
 \operatorname{Im}\Gamma_X(tg,k)=\operatorname{Im}\Gamma_X(g,tk)+\op(1).
\]
Transferring one factor $t$ at a time, we find for any nonnegative integers $a,b$,
\[
 \operatorname{Im}\Gamma_X(t^a,t^b)
 =\operatorname{Im}\Gamma_X(1,t^{a+b})+\op(1)
 =\operatorname{Im}\Gamma_X(t^b,t^a)+\op(1).
\]
On the other hand, according to the definition of $\Gamma_X$ we have $\operatorname{Im}\Gamma_X(t^b,t^a)=-\operatorname{Im}\Gamma_X(t^a,t^b)$. Combining the above two relations, we get $\operatorname{Im}\Gamma_X(t^a,t^b)=\op(1)$, which by linearity gives the desired result for any two polynomials with real coefficients.

Finally, for an interval $I\subseteq[0,R]$ and a polynomial $P$ with real coefficients, taking $g=k=\ind_I-P$ in \eqref{eq:fdd-real}, we have
\[
 \sum_p |d_p(\ind_I-P)|^2\convp\|\ind_I-P\|_2^2 .
\]
We first approximate $\ind_I$ in $L^2[0,R]$ by a continuous piecewise linear function which differs from $\ind_I$ only near the endpoints of $I$. Then by the Weierstrass approximation theorem~\cite[Theorem~7.26]{Rudin} we can approximate this function uniformly by a polynomial with real coefficients. Making the same approximation for $\ind_J$ and applying the \mbox{Cauchy-Schwarz} inequality to the error terms we obtain $\Gamma_X(\ind_I,\ind_J)\convp|I\cap J|$.

Returning to $g=\sum_j b_j\ind_{J_j}$, we have $|J_j\cap J_k|=0$ for $j\ne k$. Therefore,
\[
 \sum_p |d_p(g)|^2\convp\sum_{j=1}^m |b_j|^2(t_j-t_{j-1}).
\]

\medskip
\noindent\emph{The conditional variances and the martingale central limit theorem.} In order to apply the martingale central limit theorem, we have to replace $|d_p(g)|^2$ in the above summation by its conditional expectation. By \eqref{eq:fdd-one} and the \mbox{Cauchy-Schwarz} inequality, we have $\sum_p\E_{p^-}|d_p(g)|^2=O_{\Prob}(1)$.

For $\eta>0$ and $z_1,\ldots,z_m\in\C$ we have
\[
 \left|\sum_{j=1}^m z_j\right|^2
 \ind_{\{|\sum_j z_j|>\eta\}}
 \le 4m\sum_{j=1}^m |z_j|^2\ind_{\{|z_j|>\eta/(2m)\}},
\]
since the sum of the absolute values of those $z_j$ for which $|z_j|\le\eta/(2m)$ is at most $\eta/2$. Taking $z_j=b_jD_p(I_j)/\sqrt v$ in the above inequality and summing over $p$ after taking the conditional expectation $\E_{p^-}$, we deduce from \eqref{eq:fdd-one} and \eqref{eq:scale} that
\[
 \sum_p \E_{p^-}\!\left[|d_p(g)|^2\ind_{\{|d_p(g)|>\eta\}}\right]\convp0 .
\]

Next we divide $|d_p(g)|^2$ into two parts according to the size of $|d_p(g)|$. Let $\alpha,M,\delta$ be fixed positive numbers and put $U_p=|d_p(g)|^2\ind_{\{|d_p(g)|\le\alpha\}}$ and $V_p=|d_p(g)|^2-U_p$. We first deal with the estimation of $\sum_p(U_p-\E_{p^-}U_p)$. For this purpose we have
\[
 \operatorname{Var}_{p^-}\!\left(
 |d_p(g)|^2\ind_{\{|d_p(g)|\le\alpha\}}\right)
 \le\alpha^2\E_{p^-}|d_p(g)|^2.
\]
Thus the variance of the sum of $U_p-\E_{p^-}U_p$, stopped just before the partial sum of $\E_{p^-}|d_p(g)|^2$ would exceed $M$, is at most $\alpha^2M$. As for the estimation of $\sum_p V_p$, we stop just before the partial sum of $\E_{p^-}V_p$ would exceed $\delta$, in which case the expectation of the stopped sum is at most $\delta$. Therefore, by Chebyshev's inequality and Markov's inequality, respectively, we obtain for any $\lambda>0$
\begin{gather*}
 \Prob\left(\left|\sum_p(U_p-\E_{p^-}U_p)\right|>\lambda\right)
 \le \Prob\left(\sum_p\E_{p^-}|d_p(g)|^2>M\right)+\frac{\alpha^2M}{\lambda^2},\\
 \Prob\left(\sum_p V_p>\lambda\right)
 \le \Prob\left(\sum_p\E_{p^-}V_p>\delta\right)+\frac{\delta}{\lambda}.
\end{gather*}

For any fixed $\alpha>0$, by the conditional Lindeberg condition proved above we have $\sum_p\E_{p^-}V_p=\op(1)$. Then by letting $X\to\infty$ in the above two inequalities and taking first $M$ sufficiently large and then $\alpha,\delta$ sufficiently small, we obtain
\[
 \sum_p\bigl(\E_{p^-}|d_p(g)|^2-|d_p(g)|^2\bigr)=\op(1).
\]

Conditionally on the values at primes less than $p$, $d_p(g)$ is a polynomial in $f(p)$ with zero constant term. Thus $\E_{p^-}d_p(g)=\E_{p^-}[d_p(g)^2]=0$ and
\begin{align*}
 \sum_p \E_{p^-}\bigl[(\sqrt2\operatorname{Re} d_p(g))^2\bigr]
  &=\sum_p \bigl(\E_{p^-}|d_p(g)|^2+
                       \operatorname{Re}\E_{p^-}[d_p(g)^2]\bigr)\\
  &=\sum_p \E_{p^-}|d_p(g)|^2\\
  &=\sum_p |d_p(g)|^2+\op(1)\\
  &\convp \sum_{j=1}^m |b_j|^2(t_j-t_{j-1}).
\end{align*}
Since $|\sqrt2\operatorname{Re}d_p(g)|\le\sqrt2|d_p(g)|$, the conditional Lindeberg condition also holds for the real projection. Therefore, we can complete the proof of Lemma~\ref{lem:local} for Steinhaus functions by applying the real martingale central limit theorem~\cite[Theorem~4]{Lalley}.

\subsection{Maximal partial sums}\label{sec:s-tightness}

Let $J=(x,x+h]$, where $x\asymp X$ and $h/H\to d>0$. Throughout the range $H\to\infty$, $H=o(X)$, put
\[
 Y(J)=\frac{S(J)}{\sqrt{v_1(x,h)}},\qquad
 M_J=\max_{x\le k\le x+h}\frac{1}{\sqrt{v_1(x,h)}}
                   \left|\sum_{x<n\le k}f(n)\right|.
\]
To control the error on all $N$ intervals of the partition we shall prove that, for every fixed $s>2$ and $y>0$,
\begin{equation}\label{eq:maxprob}
 \limsup_{X\to\infty}\Prob(M_J>y)\ll_s y^{-s}.
\end{equation}
To see why we take $s>2$, suppose for the moment that \eqref{eq:maxprob} holds. Fix $N$ and put $\delta=R/N$. For the intervals $J_j=(a_j,b_j]$ in Section~\ref{sec:path-completion} we have
\[
 \frac{b_j-a_j}{H}\to\delta,\qquad
 \frac{v_1(a_j,b_j-a_j)}{v}\to\delta
\]
by \eqref{eq:scale}. Thus for sufficiently large $X$ the error of interpolation on the $j$th interval is at most $3\sqrt\delta\,M_{J_j}$. By \eqref{eq:maxprob},
\begin{align*}
 \limsup_{X\to\infty}
  \Prob\bigl(\|W_{u,X}-W_{u,X}^{[N]}\|_\infty>\varepsilon\bigr)
   &\le \sum_{j=1}^N\limsup_{X\to\infty}
             \Prob\!\left(M_{J_j}>\frac{\varepsilon}{3\sqrt\delta}\right)\\
   &\ll_s N\left(\frac{\sqrt\delta}{\varepsilon}\right)^s\\
  &\ll_{R,s,\varepsilon} N^{1-s/2}.
\end{align*}
Since $s>2$, the last expression tends to zero as $N\to\infty$, which gives \eqref{eq:grid-error}.

We now prove \eqref{eq:maxprob}. One might try to estimate the $s$th moment of $M_J$ directly. However, since the maximum includes the sum over the whole of $J$, for $s>2$ we have
\[
 \E M_J^s\ge \E|Y(J)|^s
 \ge \bigl(\E|Y(J)|^2\bigr)^{s/2}
 =\left(\frac{h}{v_1(x,h)}\right)^{s/2}.
\]
The last expression may tend to infinity. We shall therefore express the partial sums as projections of $Y(J)$, divide $Y(J)$ into two parts according to its absolute value and apply a maximal inequality with a different exponent to each part.

Let $\mathcal P$ be the set of primes up to $x+h$. We regard $Y(J)$ as a function of $\omega=(f(p))_{p\in\mathcal P}$ on the torus $\mathbb T^{\mathcal P}$ with normalized Haar measure, where $\mathbb T$ is the unit circle. For $a\in\Z^{\mathcal P}$ we assign to the monomial $\omega^a=\prod_{p\in\mathcal P}\omega_p^{a_p}$ the frequency $\sum_{p\in\mathcal P}a_p\log p$. Let $P_{\le\log k}$ retain the terms of a trigonometric polynomial whose frequencies do not exceed $\log k$. Since the frequency of $f(n)$ is $\log n$ for $n\le x+h$, we have
\[
 P_{\le\log k}Y(J)=\frac{1}{\sqrt{v_1(x,h)}}\sum_{x<n\le k}f(n),
 \qquad M_J=\max_{x\le k\le x+h}|P_{\le\log k}Y(J)|.
\]
On truncating $Y(J)$ according to its absolute value we may introduce negative powers of the coordinates $\omega_p$. We therefore need the following form of the \mbox{Carleson-Hunt} inequality.

\begin{lemma}[Maximal inequality for the projections]\label{lem:projections}
For $1<q<\infty$ the projections $P_{\le\log k}$ extend to $L^q(\mathbb T^{\mathcal P})$, and for every $G$ in this space we have
\[
 \left\|\max_{x\le k\le x+h}|P_{\le\log k}G|\right\|_q\ll_q\|G\|_q,
\]
where the implied constant is independent of $x$, $h$ and the number of primes.
\end{lemma}

\begin{proof}[\normalfont\bfseries Proof of Lemma~\ref{lem:projections}]
Suppose first that $G$ is a trigonometric polynomial. We choose nonnegative integers $b_p$ so that all the powers of each $\omega_p$ in $\omega^bG$ are nonnegative. Put $D=\prod_{p\in\mathcal P}p^{b_p}$. Multiplication by $\omega^b$ adds $\log D$ to each frequency, so that
\[
 P_{\le\log(Dk)}(\omega^bG)=\omega^b P_{\le\log k}G.
\]
Since $|\omega^b|=1$, the desired estimate follows by applying the \mbox{Carleson-Hunt} inequality of Defant and Schoolmann~\cite[Corollary~2.3]{DS} to $\omega^bG$. By the \mbox{Stone-Weierstrass} theorem~\cite[Theorem~7.33]{Rudin}, trigonometric polynomials are dense in $L^q(\mathbb T^{\mathcal P})$. Thus each projection extends by continuity and the estimate follows by approximation, since the maximum is over finitely many $k$.
\end{proof}

We now return to \eqref{eq:maxprob}. Suppose that $1<p<r<2<s$ and $A>0$ are fixed. We have $Y(J)\convd G_{\C}$ by~\cite[Theorem~1.1]{HSX} and $\E|Y(J)|^r\ll_r1$ by \eqref{eq:caich}, where $G_{\C}$ denotes a standard complex Gaussian random variable. Write
\[
 Y(J)=Y(J)\ind_{\{|Y(J)|\le A\}}+Y(J)\ind_{\{|Y(J)|>A\}}.
\]
We apply Lemma~\ref{lem:projections} with $q=s$ to the first term and with $q=p$ to the second. Then by Markov's inequality we obtain
\begin{align*}
 \Prob(M_J>y)
 &\le C_s y^{-s}\E[|Y(J)|^s\ind_{\{|Y(J)|\le A\}}]
       +C_p y^{-p}\E[|Y(J)|^p\ind_{\{|Y(J)|>A\}}]\\
 &\le C_s y^{-s}\E[|Y(J)|^s\ind_{\{|Y(J)|\le A\}}]
       +C_p y^{-p}A^{p-r}\E|Y(J)|^r .
\end{align*}
For fixed $A$ the integrand in the first expectation is bounded and continuous except on the circle $|z|=A$. Hence by the mapping theorem~\cite[Theorem~2.7]{Billingsley} this expectation tends to $\E[|G_{\C}|^s\ind_{\{|G_{\C}|\le A\}}]$ since $\Prob(|G_{\C}|=A)=0$. Since $p-r<0$, the second term is $O_{p,r}(y^{-p}A^{p-r})$. Thus we obtain \eqref{eq:maxprob} by letting first $X\to\infty$ and then $A\to\infty$.

This proves Theorem~\ref{th:path} in the Steinhaus case by Lemmas~\ref{lem:local} and~\ref{lem:path-criterion}. The sufficiency in Theorem~\ref{th:steinhaus} follows from Section~\ref{sec:window-path} and the necessity from Section~\ref{sec:necessity}.

\section{The Rademacher model}\label{sec:real}

\subsection{Joint limits on a fixed grid}\label{sec:r-increments}

Put $J=\bigcup_{j=1}^m I_j$ and $v=v_2(X,H)$. By the \mbox{Cram\'er-Wold} theorem~\cite[Theorem~29.4]{BillingsleyPM}, to prove Lemma~\ref{lem:local} it suffices to show that for any fixed $b_1,\ldots,b_m\in\R$,
\[
 \frac1{\sqrt v}\sum_{j=1}^m b_j S(I_j)
 \convd N\Bigl(0,\sum_{j=1}^m b_j^2\lambda_j\Bigr).
\]
If $\sum_j b_j^2\lambda_j=0$, the limit is understood to be the constant zero. For $H\le H_0$ we have $v\sim c_2H$. For $H>H_0$ we use the conditional variance estimates of~\cite{R}.

\textbf{Case 1.} Suppose that $H\le H_0$. We first choose $T\subseteq\mathcal T(J)$ with $|\mathcal T(J)\setminus T|=o(H)$, such that only $o(H^2)$ ordered quadruples in $T^4$ have square product without forming two equal pairs. Denote the number of such quadruples among all the square-free integers in $J$ by $N_{\rm np}(J)$. If $|J|\le u/(\log u)^2$, we have by~\cite[Proposition~3.1]{CS}
\[
 N_{\rm np}(J)\ll |J|^2\frac{|J|}{u}\log u
            \left(1+\frac{|J|}{u}\log u\right)=o(H^2).
\]
Thus we may take $T=\mathcal T(J)$ in this range. For larger $|J|$ we use the truncation in the proof of~\cite[Corollary~9.2]{SX}. We choose $\epsilon>0$ so small that $2\log 2-1+6\epsilon<9/20$, and take $T=\{n\in\mathcal T(J):\Omega(n)\le(1+\epsilon)\log\log u\}$, where $\Omega(n)$ counts prime factors with multiplicity. Since $|J|\asymp H$, the estimates in that proof give the two assertions concerning $T$.

We attach the weight $b_j$ to each $n\in T\cap I_j$ and denote the sum of the squared weights by $V$. Writing $h_p=\#\{n\in T:P(n)=p\}$, we have $\max_p h_p=o(H)$ by~\cite[Lemma~3.3]{SX}. It follows that
\[
 \frac{V}{v}\to\sum_j b_j^2 \lambda_j,\qquad
 \sum_p h_p^2\le (\max_p h_p)|T|=o(H^2).
\]
If $\sum_j b_j^2\lambda_j>0$, then $V\asymp H$. After dividing the weights by a fixed constant so that their absolute values are at most one, we may apply the weighted real central limit theorem~\cite[Lemma~4.7]{R}, in view of the above count of quadruples and the estimate $\max_p h_p=o(V)$. By orthogonality the mean square of the omitted sum is $o(H)$, so we may put back the omitted terms. If $\sum_j b_j^2\lambda_j=0$, the normalized sum itself tends to zero in $L^2$ by the same orthogonality argument. This proves the assertion in the first case.

\textbf{Case 2.} Suppose that $H>H_0$. We first consider an interval $I=(a,a+h]$ with $a\asymp X$ and $h\asymp H$. In this case $a/\sqrt{\log a}=o(h)$, so we are in the range of~\cite{R}. Moreover, $\lambda_j=t_j-t_{j-1}$ by the estimate $|\mathcal T(I)|=c_2h+O(\sqrt X)$, which follows on applying~\cite[Theorem~333]{HW} at the two endpoints of $I$. Since every integer contributing to the sum is square-free, its largest prime factor occurs just once. Therefore, we can write
\[
 D_p(I)=\varepsilon_p A_p(I),\qquad
 A_p(I)=\sum_{\substack{a/p<n\le(a+h)/p\\P(n)<p}}f(n).
\]
Here $A_p(I)$ depends only on the signs at primes less than $p$. Since $\varepsilon_p^2=1$, we have
\[
 D_p(I)^2=\varepsilon_p^2 A_p(I)^2=A_p(I)^2
          =\E_{p^-}D_p(I)^2=B_p(I).
\]
Thus the two sums of squares in \eqref{eq:fdd-one} are equal.

Let $\F_y$ be the $\sigma$-field generated by the signs at primes up to $y$. Put $z_I=a^{1/\log\log\log a}$, $v_I=v_2(a,h)$, $Q=\sum_{p>z_I}A_p(I)^2$ and $V_I=\E(Q\mid\F_{z_I})$. We recall the estimates \mbox{(2.1)--(2.4)} of~\cite[Lemma~2.1, Corollary~2.3, Theorem~2.22, and Proposition~3.8]{R} in the following form.
\[
 \E\Big|\sum_{p\le z_I}D_p(I)\Big|^2=o(v_I),\qquad \sum_{p>z_I}\E A_p(I)^4=o(v_I^2),\qquad \frac{V_I}{v_I}\convp1,\qquad \frac{\E[(Q-V_I)^2\mid\F_{z_I}]}{v_I^2}\convp0 .
\]
By orthogonality $\E\sum_{p\le z_I}A_p(I)^2=o(v_I)$. The estimate for $\E[(Q-V_I)^2\mid\F_{z_I}]$ and conditional Chebyshev's inequality give $Q-V_I=\op(v_I)$. Consequently
\[
 \frac{1}{v_I}\sum_p B_p(I) =\frac{1}{v_I}\sum_p D_p(I)^2 =\frac{1}{v_I}\sum_{p\le z_I}A_p(I)^2 +\frac{Q-V_I}{v_I}+\frac{V_I}{v_I} \convp 1.
\]
For each $\eta>0$,
\[
 \Prob\!\left(\max_p |A_p(I)|>\eta\sqrt{v_I}\right)
 \le \frac{\sum_{p\le z_I}\E A_p(I)^2}{\eta^2v_I}
       +\frac{\sum_{p>z_I}\E A_p(I)^4}{\eta^4v_I^2}=o(1).
\]
Since $|D_p(I)|=|A_p(I)|$ is known given the signs at primes less than $p$, the Lindeberg sum in \eqref{eq:fdd-one} vanishes outside this event.

Next we estimate the mixed terms in the conditional variance. Put $J_s=(u,u+\lfloor Hs\rfloor]$ for $0\le s\le R$. Suppose that $0<s<t\le R$. We apply \eqref{eq:fdd-one} and \eqref{eq:scale} to $J_s$, $J_t$ and $J_t\setminus J_s$. By polarization,
\[
 \frac{2}{v}\sum_p A_p(J_s)A_p(J_t)
 =\frac1v\sum_p\bigl\{A_p(J_s)^2+A_p(J_t)^2
                          -A_p(J_t\setminus J_s)^2\bigr\}
 \convp s+t-(t-s)=2s .
\]
The choices of $z_I$ for the three intervals need not be the same, since we are now summing over all primes. The formula also holds for $s=0$ or $s=t$. For $j<k$, taking differences at both pairs of endpoints, we obtain
\begin{align*}
 \frac1v\sum_p A_p(I_j) A_p(I_k)
 &=\frac1v\sum_p \big(A_p(J_{t_j})-A_p(J_{t_{j-1}})\big)
                   \big(A_p(J_{t_k})-A_p(J_{t_{k-1}})\big)\\
 &\convp t_j-t_j-t_{j-1}+t_{j-1}=0.
\end{align*}
Therefore, in view of $\sum_j b_jD_p(I_j)=\varepsilon_p\sum_j b_jA_p(I_j)$, we obtain
\[
 \frac1v\sum_p\left(\sum_j b_j A_p(I_j)\right)^2
 =\sum_{j,k} b_jb_k\frac1v\sum_p A_p(I_j)A_p(I_k)
 \convp\sum_j b_j^2(t_j-t_{j-1}).
\]
On the other hand, we have $\max_p|\sum_j b_jA_p(I_j)|\le\sum_j|b_j|\max_p|A_p(I_j)|=\op(\sqrt v)$. Since the absolute value of each martingale difference is determined by the signs at the preceding primes, we obtain the conditional Lindeberg condition by the same method as above. Then we can complete the proof of Lemma~\ref{lem:local} for Rademacher functions by applying the real martingale central limit theorem~\cite[Theorem~4]{Lalley}.

\subsection{Maximal partial sums}\label{sec:r-tightness}

For integers $a<b$ and $I=(a,b]$ put
\[
 \mathcal M(I)=\max_{a\le k\le b}|S((a,k])|.
\]
Let $\mathcal I_N$ consist of the intervals $(a_j,b_j]$, $1\le j\le N$, of Section~\ref{sec:path-completion}. By the estimate for the error of interpolation in that section, we can prove \eqref{eq:grid-error} by showing that for every $\varepsilon>0$,
\[
 \lim_{N\to\infty}\limsup_{X\to\infty}
 \Prob\!\left(\max_{I\in\mathcal I_N}\mathcal M(I)>\varepsilon\sqrt v\right)=0.
\]
By Lemma~\ref{lem:path-criterion} we may let $N$ run through the powers of two. We may take $u=X$, since the same argument with $u$ in place of $X$ gives the estimate with normalization $\sqrt{v_2(u,H)}$, and $v_2(u,H)\sim v_2(X,H)$ by \eqref{eq:scale}.

\medskip
In Lemma~\ref{lem:ret-max} we estimate the fourth moment of the maximum for the truncated sums on intervals of length $h\ll H_0$. In Lemma~\ref{lem:omitted} we deal with the omitted terms. These two estimates suffice when $H\le H_0$. For $H>H_0$ we shall use them again at the last stage of a dyadic subdivision. At the preceding stages we use a common upper bound for the conditional variances in Lemma~\ref{lem:common-var} to estimate the maximal partial sums in Lemma~\ref{lem:dyadic-max}.

As in the proof of Lemma~\ref{lem:local}, we take $\epsilon_0>0$ so small that $2\log 2-1+6\epsilon_0<9/20$. For $I=(a,b]$ put
\[
 \widetilde S(I)=\sum_{\substack{n\in I\\ \Omega(n)\le(1+\epsilon_0)\log\log X}} f(n),
 \qquad
 \widetilde{\mathcal M}(I)=\max_{a\le k\le b}\big|\widetilde S((a,k])\big|.
\]
Here only the square-free integers contribute to the sum.

\begin{lemma}[Fourth moments of the truncated sums]\label{lem:ret-max}
Let $C_0>0$ be fixed. Suppose that $I=(a,a+h]$, where $a$ and $h$ are integers with $a\asymp X$ and $1\le h\le C_0H_0$. Then
\begin{equation}\label{eq:ret-fourth}
 \E|\widetilde S(I)|^4\ll h^2,\qquad
 \E\widetilde{\mathcal M}(I)^4\ll h^2.
\end{equation}
If $h\ll X/\log X$, we may replace the condition on $\Omega(n)$ in both estimates by $n\in A$ for any prescribed set $A$ of square-free integers in $I$.
\end{lemma}

\begin{proof}[\normalfont\bfseries Proof of Lemma~\ref{lem:ret-max}]
We first estimate the fourth moment of the sum over $I$. For $h\ll X/\log X$ we may sum over any prescribed subset of the square-free integers in $I$, since all terms remaining after we take expectations are nonnegative. The diagonal contributes $O(h^2)$, and by~\cite[Proposition~3.1]{CS} the contribution from the other quadruples is $O(h^2(h/a)\log a\,\{1+(h/a)\log a\})$.

For $X/\log X\ll h\le C_0H_0$, we follow the proof of~\cite[Corollary~9.2]{SX}. Since $a\asymp X$, all the integers we have kept satisfy $\Omega(n)\le(1+2\epsilon_0)\log\log a$ for sufficiently large $X$. Given a quadruple for which $n_1n_2n_3n_4$ is a square, put $r=(n_1,n_2)$ and $s=(n_3,n_4)$. The two square-free integers $n_1n_2/r^2$ and $n_3n_4/s^2$ must be equal, so by~\cite[Lemma~3.4]{SX} we may write
\[
 n_1=rg_1b_1,\qquad n_2=rg_2b_2,\qquad
 n_3=sg_1b_2,\qquad n_4=sg_2b_1,
\]
where $(g_1,g_2)=(b_1,b_2)=1$. If any two of the equalities $r=s$, $g_1=g_2$ and $b_1=b_2$ hold, the four integers can be arranged in two equal pairs. Denote by $N_3(I)$ the number of quadruples for which $r\ne s$, $g_1\ne g_2$ and $b_1\ne b_2$. By Case~3 in the proof of~\cite[Corollary~9.2]{SX},
\[
 N_3(I)\ll h^2(\log a)^{2(1+2\epsilon_0)\log 2-1}
           \left(\frac{h}{a}\right)^2(\log\log a)^2 .
\]
If $g_1=g_2$ or $b_1=b_2$, we have $n_1n_3=n_2n_4$ or $n_1n_4=n_2n_3$, respectively. The number of non-diagonal solutions is $o(h^2)$ by~\cite[Proposition~4.1]{SX} and our choice of $\epsilon_0$. Finally, when $r=s$ we have $n_1n_2=n_3n_4$, to which the same estimate applies. This proves the first estimate in \eqref{eq:ret-fourth} uniformly in $a$ and $h$.

We now use a dyadic subdivision to estimate $\widetilde{\mathcal M}(I)$. Adding zeros if necessary, we may suppose that the length is a power of two not exceeding $2h$. Let $\mathcal D_j(I)$ denote the intervals obtained after $j$ successive bisections, intersected with $I$. Since an initial segment of $I$ contains at most one interval of each length in its dyadic decomposition, we have by Minkowski's inequality
\begin{align*}
 \|\widetilde{\mathcal M}(I)\|_4
 &\le\sum_j \left\|\max_{J\in\mathcal D_j(I)}|\widetilde S(J)|\right\|_4\\
 &\le\sum_j\left(\sum_{J\in\mathcal D_j(I)}\E|\widetilde S(J)|^4\right)^{1/4}
 \ll \sqrt h\sum_{j\ge0}2^{-j/4}\ll\sqrt h.
\end{align*}
For $h\ll X/\log X$ the same argument applies to any prescribed subset, by intersecting it with each of the dyadic intervals.
\end{proof}

\noindent\emph{The omitted terms.} Put $H_R=\lceil RH\rceil$. If $H\le X/\log X$, Lemma~\ref{lem:ret-max} applies to the full sums on the intervals of the partition. Suppose now that $H>X/\log X$. We denote by $\mathcal E_0$ the set of square-free integers in $(u,u+H_R]$ for which $\Omega(n)>(1+\epsilon_0)\log\log X$. Taking $r=1+\epsilon_0$ and applying Shiu's theorem~\cite{Shiu} in the form given in~\cite[Lemma~4.2]{SX}, we obtain
\begin{align*}
 \#\mathcal E_0
 &\le r^{-r\log\log X}\sum_{u<n\le u+\lceil RH\rceil}\mu^2(n)r^{\Omega(n)}\\
 &\ll_R H(\log X)^{r-1-r\log r}=H(\log X)^{-\rho},
 \qquad \rho=r\log r-r+1>0.
\end{align*}

If we apply the \mbox{Rademacher-Menshov} inequality~\cite[Proposition~2.1]{Meaney} directly to the terms belonging to $\mathcal E_0$, the resulting bound for the mean square of the maximum is $O_R((\log H)^2\#\mathcal E_0)$. The saving of $(\log X)^{-\rho}$ above is too small to compensate for this factor. We shall therefore apply the inequality only at the endpoints of a partition and use Lemma~\ref{lem:ret-max} within each interval. Since we shall later omit a different set of integers, we give the estimate for an arbitrary set $\mathcal E$ of square-free integers. Put
\[
 z=X^{1/\log\log\log X},\qquad \Lambda=\log z,\qquad
 M=\log\Lambda,\qquad b_0=\left\lfloor\frac{X}{M\log X}\right\rfloor.
\]

\begin{lemma}[Maximal partial sums over the omitted integers]\label{lem:omitted}
Suppose that $H>X/\log X$ and $u\asymp X$. For any fixed $\varepsilon>0$ and any deterministic set $\mathcal E\subseteq\mathcal T((u,u+H_R])$ we have
\[
 \Prob\!\left(\max_{0\le k\le H_R}
   \left|\sum_{\substack{u<n\le u+k\\n\in\mathcal E}}f(n)\right|
      >\varepsilon\sqrt v\right)
 \ll_{R,\varepsilon}\frac{M^2\#\mathcal E}{v}+\frac{Hb_0}{v^2}.
\]
\end{lemma}

\begin{proof}[\normalfont\bfseries Proof of Lemma~\ref{lem:omitted}]
Divide $(u,u+H_R]$ into consecutive intervals $I_1,\ldots,I_m$ of length $b_0$, except possibly for the last one. Write $T_j=\sum_{n\in I_j\cap\mathcal E}f(n)$. Each partial sum in the lemma consists of the sum over the preceding complete intervals and a partial sum in the interval containing its right endpoint.

Since the $T_j$ are orthogonal and $m\ll_R M\log X$, the \mbox{Rademacher-Menshov} inequality~\cite[Proposition~2.1]{Meaney} gives
\[
 \E\max_{1\le l\le m}\left|\sum_{j=1}^l T_j\right|^2
 \ll \log^2(2m)\sum_{j=1}^m\E|T_j|^2
 \ll_R M^2\#\mathcal E.
\]
For the partial sums within $I_j=(a_j,b_j]$, we use the last assertion of Lemma~\ref{lem:ret-max} with $A=I_j\cap\mathcal E$, since $|I_j|\le b_0\le X/\log X$. Thus
\[
 \sum_{j=1}^m\E\max_{a_j\le k\le b_j}
 \left|\sum_{\substack{a_j<n\le k\\n\in\mathcal E}} f(n)\right|^4
 \ll\sum_{j=1}^m |I_j|^2\le b_0H_R.
\]
Applying Markov's inequality with threshold $\varepsilon\sqrt v/2$ for each of the two maxima, we obtain the desired estimate.
\end{proof}

Taking $\mathcal E=\mathcal E_0$ in Lemma~\ref{lem:omitted} and using the above estimate for $\#\mathcal E_0$, we obtain
\[
 \Prob\!\left(\max_{0\le k\le H_R}
   \left|\sum_{\substack{u<n\le u+k\\n\in\mathcal E_0}}f(n)\right|
      >\varepsilon\sqrt v\right)
 \ll_{R,\varepsilon}\frac{M^2H(\log X)^{-\rho}}{v}+\frac{Hb_0}{v^2}=o(1).
\]
Here we have used $v\gg H/\sqrt M$. In the second term we have $v\asymp H$ for $H\le H_0$, while $Hb_0/v^2\ll(\log X)^{-11/20}$ for $H>H_0$.

\textbf{Case 1.} Suppose that $H\le H_0$. We have $v\asymp H$ in this case. For fixed $N$ each interval in $\mathcal I_N$ has length $O_R(H/N)$. Then by Lemma~\ref{lem:ret-max} we have
\[
 \Prob\!\left(\max_{I\in\mathcal I_N}\widetilde{\mathcal M}(I)>\varepsilon\sqrt v\right) \le \frac{1}{\varepsilon^4v^2} \sum_{I\in\mathcal I_N}\E\widetilde{\mathcal M}(I)^4 \ll_{R,\varepsilon}N\frac{(H/N)^2}{v^2} \ll_{R,\varepsilon}\frac1N.
\]
For $H\le X/\log X$ the above estimate holds directly for $\mathcal M$. In the remaining case we can neglect the contribution of $\mathcal E_0$ in view of the estimate just obtained for the maximum of the omitted partial sums. Then we can prove \eqref{eq:grid-error} by letting $N\to\infty$.

\textbf{Case 2.} Suppose that $H>H_0$. For fixed $N$ the preceding calculation now gives a factor $(H/v)^2/N$, which may tend to infinity with $X$. We first explain what estimate we shall need in place of the fourth moment bound used in Case~1.

We bisect $(X,X+H_R]$ successively, so that at stage $j$ there are $2^j$ intervals of length $h_j+O(1)$, where $h_j=H_R\,2^{-j}$. In the dyadic decomposition of an initial segment we use at most one complete interval at each stage. Thus we seek a bound for the maximum of the absolute values of the sums at stage $j$ which is summable over $j$.

Put $\sigma_j^2=h_j\min\{1,\log(X/h_j)/\sqrt M\}$. Suppose for the moment that $\E|S(I)|^4\ll \sigma_j^4$ for each interval $I$ at stage $j$. Then, using \eqref{eq:dyadic-scales} below in the last step, we would have
\[
 \frac{1}{\sqrt v}\left\|\max_I |S(I)|\right\|_2
 \le \frac{1}{\sqrt v}\left(\sum_I\E|S(I)|^4\right)^{1/4}
 \ll 2^{j/4}\sqrt{\frac{\sigma_j^2}{v}}
 \ll_R (1+j)^{1/2}2^{-j/4}.
\]
The last expression is summable over $j$. However, even $\E|S(I)|^2$ may be considerably larger than $\sigma_j^2$. We shall therefore fix the signs at the small primes and estimate the conditional fourth moments. This will enable us to obtain a summable bound on an event of probability $1-o(1)$.

We stop the subdivision when the lengths of the intervals are of order $h_{\mathrm{cut}}=\lfloor X/(\log X)^{12/25}\rfloor$. With this choice we have $h_{\mathrm{cut}}/H_0\ll(\log X)^{-3/100}$. To see why we can do so, take a partition $\mathcal I_{\mathrm{cut}}$ consisting of $O_R(H/h_{\mathrm{cut}})$ intervals of lengths comparable to $h_{\mathrm{cut}}$. By Lemma~\ref{lem:ret-max} we obtain
\begin{align}
 \Prob\!\left(\max_{I\in\mathcal I_{\mathrm{cut}}}\widetilde{\mathcal M}(I)>\varepsilon\sqrt v\right)
 &\ll_{R,\varepsilon}\frac{H}{h_{\mathrm{cut}}}\frac{h_{\mathrm{cut}}^2}{v^2}
 \ll_{R,\varepsilon}M(\log X)^{-3/100}=o(1).
 \label{eq:bottom}
\end{align}
Here we have made use of the estimates $h_{\mathrm{cut}}/H\ll(\log X)^{-3/100}$ and $H/v\ll\sqrt M$. By our estimate for the contribution of $\mathcal E_0$, we may also replace $\widetilde{\mathcal M}$ by $\mathcal M$ in \eqref{eq:bottom}.

\medskip
It remains to estimate the sums over complete intervals at the preceding stages. We first consider their conditional variances.

Denote by $\E_{z'}=\E(\,\cdot\mid\F_{z'})$ the conditional expectation given the signs at primes not exceeding $z'$. Put $d_z=\prod_{p\le z}(1-p^{-1})$, $Z_z=\prod_{p\le z}(1+p^{-1})$ and
\[
 F_z(t)=\prod_{p\le z}(1+\varepsilon_p p^{-1/2-\ii t}),\qquad
 s(T)=\min\left\{1,\frac{\log T}{\sqrt M}\right\}.
\]
For an interval $I\subseteq(X,X+H_R]$ we divide the sum $S(I)$ into two parts $S_{\le z'}(I)$ and $S_{>z'}(I)$ according as the largest prime factor of the integer under consideration is at most $z'$ or greater than $z'$. We write
\[
 Q_{z'}(I)=\sum_{p>z'}A_p(I)^2,\qquad
 V_{z'}(I)=\E_{z'} Q_{z'}(I),\qquad
 \Delta_{z'}(I)=\operatorname{Var}_{z'}(Q_{z'}(I))
              =\E_{z'}[(Q_{z'}(I)-V_{z'}(I))^2].
\]
For each integer contributing to $S_{>z'}(I)$, we denote by $r$ the product of its prime factors greater than $z'$. Then $r>1$ is square-free and we have
\[
 S_{>z'}(I)=\sum_r a_{z',I}(r)f(r),\qquad
 a_{z',I}(r)=\sum_{\substack{rm\in I\\P(m)\le z'}}f(m).
\]
Here $r$ runs over the square-free integers greater than one with all prime factors exceeding $z'$. By conditional orthogonality, first of the martingale differences $D_p(I)$ and then of the variables $f(r)$, we have
\[
 V_{z'}(I)=\sum_{p>z'}\E_{z'} D_p(I)^2
          =\E_{z'}|S_{>z'}(I)|^2
          =\sum_r a_{z',I}(r)^2.
\]
Here we apply the estimates in~\cite{R} with the same choice of $z$ for all the intervals. In fact, if $a$ denotes the left endpoint of $I$, we have $z\le a^{1/\log\log\log a}$ in the estimation of smooth numbers and $\log a/\Lambda\asymp\log M$ uniformly for $a\sim X$ in the application of the sieve and the estimation of the Euler product.

We now explain why we seek a common upper bound for the conditional variances. In passing from the conditional fourth moments to the mean square of the maximum at stage $j$, we have to estimate $\big(\sum_I V_z(I)^2\big)^{1/2}$. Suppose that for some event $\mathcal G$ we have $\E[\ind_{\mathcal G}V_z(I)]\ll \sigma_j^2$ for each $I$. Then by summing these estimates separately we obtain only
\[
 \E\left[\ind_{\mathcal G}\left(\sum_I V_z(I)^2\right)^{1/2}\right]
 \le \sum_I\E[\ind_{\mathcal G}V_z(I)]\ll 2^j\sigma_j^2.
\]
On taking square roots and dividing by $\sqrt v$, this gives $2^{j/2}\sigma_j/\sqrt v$, which does not decrease with $j$ by the definition of $\sigma_j^2$. We therefore seek a bound of order $2^{j/2}\sigma_j^2$ before taking square roots. Suppose now that $V_z(I)\le P_h+R_I$ for each of the $2^j$ intervals, where $h=h_j$, $P_h$ is independent of the position of $I$ and $P_h,R_I\ge0$. Then
\[
 \left(\sum_I V_z(I)^2\right)^{1/2}
 \le 2^{j/2}P_h+\sum_I R_I.
\]
Thus it suffices to choose $\mathcal G$ of probability $1-o(1)$ for which $\E[\ind_{\mathcal G}P_{h_j}]\ll \sigma_j^2$ and to bound the sum of the expectations of the errors $R_I$.

\par\medskip\noindent\begin{minipage}{\linewidth}
\begin{lemma}[A common upper bound for the conditional variances]\label{lem:common-var}
Suppose that $H>H_0$. For each $h_{\mathrm{cut}}\le h\le H_R$ there exists a nonnegative $\F_z$-measurable random variable $P_h$ with the following property. For every interval $I\subseteq(X,X+H_R]$ with $h/2\le |I|\le2h$ there is a random variable $R_I\ge0$ such that
\begin{equation}\label{eq:shared-errors}
 V_z(I)\le P_h+R_I,\qquad
 \E R_I+\E|S_{\le z}(I)|^2\ll hM^{-60}.
\end{equation}
Moreover, there is a single event $\mathcal G\in\F_z$ of probability $1-o(1)$ such that for every $h_{\mathrm{cut}}\le h\le H_R$ we have
\begin{equation}\label{eq:shared-moments}
 \E[\ind_{\mathcal G}P_h]\ll h s(X/h).
\end{equation}
\end{lemma}
\end{minipage}\par

\begin{proof}[\normalfont\bfseries Proof of Lemma~\ref{lem:common-var}]
Put $T=X/h$ and $w(t)=\min\{T^{-1},(1+|t|)^{-1}\}$.
We first prove \eqref{eq:shared-errors}. Since we have to sum the error terms over the intervals of each subdivision, we estimate the expectation of $R_I$ before applying Markov's inequality. Denote by $V_z^*(I)$ the main term in~\cite[Proposition~2.5, (2.7)]{R}. Then for $I$ with left endpoint $a$ we have
\[
 V_z^*(I)=\frac{a d_z}{2\pi}\int_\R |F_z(t)|^2
 \left|\frac{(1+|I|/a)^{1/2+\mathrm{i}t}-1}{1/2+\mathrm{i}t}\right|^2\,dt.
\]
Put $R_I=|V_z(I)-V_z^*(I)|$. Since $T_I=2/\log(1+|I|/a)\asymp T$, the square of the quotient in the integrand is $\ll w(t)^2$. Therefore, we can take $P_h=CXd_z\int_\R |F_z(t)|^2w(t)^2\,dt$ for a sufficiently large constant $C$. Keeping $z$ fixed in the sieve and endpoint estimates of that proposition and including the tail bound obtained by Rankin's trick and the error from restricting the rough factor to square-free integers, we obtain, before applying Markov's inequality,
\[
 \E R_I \ll_A \frac{h\log X+X}{\Lambda M^A} +\frac{X+\sqrt{Xh}}{\Lambda} +hM^{-A}+\frac hz+\sqrt X \ll hM^{-60}.
\]
In the last step we used $X/h\ll(\log X)^{12/25}$ and took $A$ sufficiently large. Similarly, since $h_{\mathrm{cut}}\gg X/\sqrt{\log X}$, we have $\E|S_{\le z}(I)|^2\ll hM^{-60}$ by~\cite[Lemma~2.1]{R}.

To prove \eqref{eq:shared-moments}, observe that only the weight $w(t)$ in $P_h$ depends on $h$. Therefore, we may choose the weak barrier according to $|t|$ before fixing $h$.

Put $T_{\min}=X/H_R$, the smallest possible value of $T=X/h$. Since $T_{\min}\to\infty$, we may use the weak barrier with parameter $T_{\min}$ throughout $[1,T_{\min}]$. For the remaining positive frequencies we divide the range into intervals $[D,2D]$ with $D=2^\ell T_{\min}$, $\ell\ge0$, and use the weak barrier with parameter $D$ on each such interval. In both cases, if the logarithm of the parameter is at least $\sqrt M$, we impose no restriction, since $\E|F_z(t)|^2=Z_z$ then suffices.

Denote the event on $[D,2D]$ by $\mathcal B_D$. Applying the argument leading to~\cite[(2.38)]{R} with the same choice of $z$ for all the intervals, we obtain
\[
 \Prob(\mathcal B_D^c)\ll\exp\{-c(\log D)^{1/100}\},\qquad
 \E[\ind_{\mathcal B_D}|F_z(t)|^2]\ll Z_zs(D)
 \quad(D\le t\le2D).
\]
In the proof of the second estimate it suffices to impose the barrier at $t$ alone. By using the same method as in the proofs of Propositions~2.11 and~2.17 of~\cite{R}, we obtain the corresponding estimates on $[1,T_{\min}]$ with parameter $T_{\min}$. Denoting the intersection of all the above events by $\mathcal G_{\rm b}$, we get
\[
 \Prob(\mathcal G_{\rm b}^{\,c})\ll \sum_{\ell\ge0}
       \exp\{-c(\log T_{\min}+\ell)^{1/100}\}=o(1).
\]
Next we consider the contribution of the frequencies satisfying $|t|\le1$. By~\cite[(2.9)]{R} and Markov's inequality, the event
\[
 \mathcal G=\mathcal G_{\rm b}\cap
 \left\{\int_{-1}^1|F_z(t)|^2\,dt\le Z_z\sqrt{T_{\min}}/\sqrt M\right\}
\]
has probability $1-o(1)$. According to the definition of $\mathcal G$, we have $\mathcal G\subseteq\mathcal B_D$ for each $D$ under consideration. Therefore, by making use of $s(D)\le s(t)$ for $D\le t\le2D$ and combining the above estimates on $[1,T_{\min}]$ and $[D,2D]$, we obtain by symmetry
\[
 \E[\ind_{\mathcal G}|F_z(t)|^2]\ll Z_zs(\max(T_{\min},|t|))\qquad(|t|\ge1).
\]
Since $T\ge T_{\min}$ and $s(t)/s(T)\le\log t/\log T$ for $t\ge T$, it follows that
\[
 \int_1^\infty w(t)^2s(\max(T_{\min},t))\,dt
 \le \frac{s(T)}T+
       \frac{s(T)}{\log T}\int_T^\infty\frac{\log t}{t^2}\,dt
 \ll \frac{s(T)}T.
\]
Using the bound on $\mathcal G$ for the integral over $[-1,1]$ and the last estimate for the remaining frequencies, we obtain
\begin{align*}
 \E[\ind_{\mathcal G}P_h]
 &\ll Xd_z Z_z\left(\frac{\sqrt{T_{\min}}}{T^2\sqrt M}+\frac{s(T)}T\right)
 \ll h s(T).
\end{align*}
Here we have used $T\ge T_{\min}$ and $d_zZ_z\asymp1$.
\end{proof}

\medskip
We now return to the dyadic subdivision of $(X,X+H_R]$. Denote by $\mathcal I^{(j)}$ the family of intervals with consecutive endpoints $X+\lfloor kH_R/2^j\rfloor$, $0\le k\le2^j$. The following estimate for the full sums will give \eqref{eq:grid-error}.

\begin{lemma}[Maximal partial sums on dyadic intervals]\label{lem:dyadic-max}
Suppose that $H>H_0$. For every fixed integer $J\ge0$ and every $\varepsilon>0$ we have
\[
 \limsup_{X\to\infty}
 \Prob\!\left(\max_{I\in\mathcal I^{(J)}}\mathcal M(I)>\varepsilon\sqrt v\right)
 \ll_{R,\varepsilon}\left(\sum_{j\ge J}(1+j)^{1/2}2^{-j/4}\right)^2.
\]
\end{lemma}

\begin{proof}[\normalfont\bfseries Proof of Lemma~\ref{lem:dyadic-max}]
Let $j_{\max}$ be the largest integer $j$ for which $h_j\ge h_{\mathrm{cut}}$. Then $j_{\max}=O_R(M)$ and the intervals at stage $j_{\max}$ have lengths comparable to $h_{\mathrm{cut}}$. By \eqref{eq:bottom} it suffices to control the complete intervals from stage $J$ to stage $j_{\max}$. Since $\sigma_j^2=h_j s(X/h_j)$, we have
\begin{equation}\label{eq:dyadic-scales}
 \frac{\sigma_j^2}{v}\ll_R (1+j)2^{-j},\qquad \frac{H}{v}\ll\sqrt M .
\end{equation}
The first inequality follows from the definition of $s$, the relation $\log(X/h_j)=\log(X/H)+j\log2+O_R(1)$ and the estimate $b(a)\asymp\min(1,a)$ for $a\ge0$.

We next consider the conditional fourth moment of $S_{>z_I}(I)$. In Section~\ref{sec:increments} we used Burkholder's inequality to estimate the square function in terms of the sum. Here we apply it in the opposite direction. To bound the fourth moment of the sum it therefore suffices to estimate $\E_{z_I} Q_{z_I}(I)^2=V_{z_I}(I)^2+\Delta_{z_I}(I)$, where $z_I$ is the cutoff used in Section~\ref{sec:r-increments}. For the second term we can apply~\cite[Proposition~3.8]{R}, but the exceptional probability is $O(M^{-c})$ for each interval. Thus at stage $j$ we get an upper bound of order $2^jM^{-c}$ for the probability that the estimate fails for some interval. For this reason we use this argument only in the first few stages. We take $0<\vartheta<c$ and put $j_0=\lfloor\vartheta\log M/\log 2\rfloor$. Then the sum of the exceptional probabilities for $0\le j\le\min(j_0,j_{\max})$ is
\[
 \ll M^{-c}\sum_{j=0}^{\min(j_0,j_{\max})}2^j\ll M^{\vartheta-c}=o(1).
\]

For $j>j_0$ we restrict the summation to integers having at most $d$ prime factors exceeding the cutoff, where $d$ will be chosen below. Once we fix the signs at primes up to the cutoff, the resulting sum is a polynomial of degree at most $d$ in the remaining independent signs. We can therefore apply Bonami's inequality. We shall choose $d$ so that the decay of $2^{-j/4}$ for $j>j_0$ compensates for the factor $3^{d/2}$ in the conditional $L^4$ bound.

Before carrying out these estimates we have to make the same choice of cutoff for all the intervals. Indeed, for an interval $I$ with left endpoint $a$, the cutoff $z_I=a^{1/\log\log\log a}$ in~\cite[Proposition~3.8]{R} depends on $a$, whereas in Lemma~\ref{lem:common-var} we used $z$ for all the intervals. In taking the maximum we wish to condition on the same set of prime signs throughout. We therefore take
\[
 z_+=(X+H_R)^{1/\log\log\log(X+H_R)},\qquad z\le z_I\le z_+\le 2z,
\]
where the last inequality follows from $H_R=o(X)$. We first transfer the bound for $\Delta_{z_I}(I)$ to $\Delta_{z_+}(I)$. The difference $Q_{z_I}(I)-Q_{z_+}(I)$ is $\F_{z_+}$-measurable. By the conditional variance formula,
\[
 \E_{z_I}\big[\Delta_{z_+}(I)\big]\le \Delta_{z_I}(I).
\]
Suppose first that $j\le\min(j_0,j_{\max})$. We have $|I|\asymp h_j\gg a/\sqrt{\log a}$. According to~\cite[Proposition~3.8]{R}, we can choose a constant $C$ such that the event $\mathcal A_I=\{\Delta_{z_I}(I)\le C \sigma_j^4 M^{-c}\}$ has probability $1-O(M^{-c})$. Since $\mathcal A_I\in\F_{z_I}$, by multiplying the above conditional variance inequality by $\ind_{\mathcal A_I}$ and taking expectations, we obtain by Markov's inequality
\[
 \PP(\Delta_{z_+}(I)>\sigma_j^4)
 \le \PP(\mathcal A_I^c)+\sigma_j^{-4}\E[\ind_{\mathcal A_I} \Delta_{z_I}(I)]
 \ll M^{-c}.
\]
Therefore, by taking the intersection of the event $\mathcal G$ of Lemma~\ref{lem:common-var} with the events $\{\Delta_{z_+}(I)\le \sigma_j^4\}$ corresponding to all the intervals at the above stages, we obtain an event $\mathcal H\in\F_{z_+}$ for which $\PP(\mathcal H^c)=o(1)$.

Next we pass from $V_z(I)$ to $V_{z_+}(I)$ in \eqref{eq:shared-errors}. We need this estimate at every stage $j\le j_{\max}$. According to the definition of $a_{z',I}(r)$, if all the prime factors of $r$ exceed $z_+$, then the difference $a_{z_+,I}(r)-a_{z,I}(r)$ consists of the terms corresponding to integers divisible by some prime in $(z,z_+]$. Hence by the above expression for $V_{z'}(I)$ we have
\[
 V_{z_+}(I)\le 2V_z(I)+
       2\sum_r|a_{z_+,I}(r)-a_{z,I}(r)|^2.
\]
By orthogonality we see that the expectation of the sum of the squared differences on the right-hand side does not exceed the number of integers in $I$ having at least one prime factor in $(z,z_+]$, for which we have the upper bound
\[
 \sum_{z<p\le z_+}\left(\frac{|I|}{p}+1\right)
 \ll \frac{h_j}{\log z}+z\ll h_j M^{-60}.
\]
By the same method we obtain the above estimate for the mean square of the difference of the two smooth sums. Therefore, on including the two errors in \eqref{eq:shared-errors}, we obtain for some $R'_I\ge0$
\begin{equation}\label{eq:larger-cutoff-variance}
 V_{z_+}(I)\ll P_{h_j}+R'_I,\qquad
 \E R'_I+\E|S_{\le z_+}(I)|^2\ll h_j M^{-60}.
\end{equation}

As for the case where $j>j_0$, we take $d=\lceil B\log M/\log\log M\rceil$ with $B$ a sufficiently large constant. We denote by $\mathcal E_d$ the set of square-free integers in $(X,X+H_R]$ having more than $d$ prime factors greater than $z_+$.

In order to estimate the number of integers belonging to $\mathcal E_d$, we put $k=\lfloor d/2\rfloor$. Suppose that $n\in\mathcal E_d$. We see that the product of the $k$ smallest prime factors of $n$ exceeding $z_+$ is at most $\sqrt n\le\sqrt{2X}$, since the product of the next $k$ such prime factors is at least as large. Then by counting the multiples of each possible product we obtain
\[
 \#\mathcal E_d\ll_R \frac{H}{k!}
        \left(\sum_{z_+<p\le 2X}\frac1p\right)^k+\sqrt X
 \ll_R H M^{-100}.
\]
Here the error term $O(\sqrt X)$ arises from the counting of multiples of the above products, the number of which is at most $\sqrt{2X}$. By Mertens' theorem on the sum of reciprocals of primes~\cite[Theorem~427]{HW}, the sum over $p$ is $\log\log(2X)-\log\log z_++o(1)=O(\log\log M)$. Moreover, each product of $k$ distinct primes occurs $k!$ times in the expansion of the $k$th power of this sum. Then the last inequality follows from $k\log(k/(C\log\log M))=(B/2+o(1))\log M$ for any fixed $C>0$ and the choice of $B$.

We now apply Lemma~\ref{lem:omitted} with $u=X$ and $\mathcal E=\mathcal E_d$. Since $\#\mathcal E_d\ll_R HM^{-100}$, we obtain
\[
 \Prob\!\left(\max_{X\le q\le X+H_R}
      \left|\sum_{\substack{X<n\le q\\n\in\mathcal E_d}}f(n)\right|
        >\varepsilon\sqrt v\right)
 \ll_{R,\varepsilon}\frac{M^2HM^{-100}}v+\frac{Hb_0}{v^2}=o(1).
\]

Let $\mathcal M_j$ denote the maximum of the absolute values of the sums over the intervals at the $j$th stage. For $j\le j_0$ we take the full sums and for $j>j_0$ we omit the integers in $\mathcal E_d$. In either case the sum includes the terms with largest prime factor at most $z_+$.

Let us estimate first the contribution from the primes exceeding $z_+$. For $j\le j_0$ we have by Burkholder's square-function inequality~\cite[Theorem~3.1]{Burkholder}
\[
 \E_{z_+}|S_{>z_+}(I)|^4\ll \E_{z_+}Q_{z_+}(I)^2
                         = V_{z_+}(I)^2+\Delta_{z_+}(I).
\]
For $j>j_0$, denote by $S^{(\le d)}_{>z_+}(I)$ the sum over those integers in $I$ having between one and $d$ prime factors above $z_+$. Conditionally on $\F_{z_+}$ this is a polynomial of degree at most $d$ in independent signs. By orthogonality,
\[
 \E_{z_+}|S^{(\le d)}_{>z_+}(I)|^2
 =\sum_{\Omega(r)\le d}a_{z_+,I}(r)^2\le V_{z_+}(I).
\]
Therefore, we can apply Bonami's inequality~\cite{Bonami} to obtain
\[
 \bigl(\E_{z_+}|S^{(\le d)}_{>z_+}(I)|^4\bigr)^{1/4}
 \le 3^{d/2}\bigl(\E_{z_+}|S^{(\le d)}_{>z_+}(I)|^2\bigr)^{1/2}
 \le 3^{d/2}\sqrt{V_{z_+}(I)},
\]
where the last inequality follows from the preceding second moment estimate.

To treat the two cases together, put
\[
 \bigl(T_j(I),\rho_j\bigr)=
 \begin{cases}
  \bigl(S_{>z_+}(I),1\bigr),&j\le j_0,\\[2pt]
  \bigl(S^{(\le d)}_{>z_+}(I),3^{d/2}\bigr),&j>j_0.
 \end{cases}
\]
Thus $\mathcal M_j=\max_I|S_{\le z_+}(I)+T_j(I)|$, where the maximum is taken over the intervals at stage $j$. By applying Jensen's inequality conditionally on $\F_{z_+}$ and combining \eqref{eq:larger-cutoff-variance} with the above fourth moment estimates, we obtain on $\mathcal H$
\begin{align*}
 \E_{z_+}\max_I|T_j(I)|^2
  &\le\left(\sum_I\E_{z_+}|T_j(I)|^4\right)^{1/2}\\
  &\ll \rho_j^2\left(\sum_I(P_{h_j}+\sigma_j^2+R'_I)^2\right)^{1/2}\\
  &\le \rho_j^2\left(2^{j/2}(P_{h_j}+\sigma_j^2)+\sum_I R'_I\right).
\end{align*}
As for the contribution of $S_{\le z_+}(I)$, we use the sum of the squares as an upper bound for the square of the maximum. Taking expectations and using $\mathcal H\subseteq\mathcal G$, \eqref{eq:shared-moments} and \eqref{eq:larger-cutoff-variance}, we obtain
\begin{align*}
 \E[\ind_{\mathcal H}\mathcal M_j^2]
 &\ll \rho_j^2\left(2^{j/2}(\E[\ind_{\mathcal H}P_{h_j}]+\sigma_j^2)
                 +\sum_I\E R'_I\right)+\sum_I\E|S_{\le z_+}(I)|^2\\
 &\ll \rho_j^2\bigl(2^{j/2}\sigma_j^2+2^j h_j M^{-60}\bigr).
\end{align*}
Then by taking square roots, dividing both sides by $\sqrt v$ and substituting $2^jh_j=H_R$ in the above estimate, we deduce from \eqref{eq:dyadic-scales} that
\[
 \frac{\|\ind_{\mathcal H}\mathcal M_j\|_2}{\sqrt v} \ll \rho_j\left(2^{j/4}\sqrt{\frac{\sigma_j^2}{v}} +M^{-30}\sqrt{\frac{H_R}{v}}\right) \ll_R\rho_j\bigl((1+j)^{1/2}2^{-j/4}+M^{-30+1/4}\bigr).
\]
By our choice of $j_0$, we have $2^{-j/4}\ll M^{-\vartheta/4}$ whenever $j>j_0$. This is more than sufficient to compensate for the loss of a factor $3^{d/2}=M^{o(1)}$ in Bonami's inequality. Therefore, in view of $2^{j_0}\asymp M^\vartheta$ and $j_{\max}=O_R(M)$, by Minkowski's inequality we obtain for any fixed $J$
\begin{align}
 \left\|\frac{\ind_{\mathcal H}}{\sqrt v}\sum_{j=J}^{j_{\max}} \mathcal M_j\right\|_2
 &\ll_R \sum_{j\ge J}(1+j)^{1/2}2^{-j/4}
  +M^{o(1)}\sum_{j>j_0}(1+j)^{1/2}2^{-j/4}
  +M^{-30+5/4+o(1)} \notag\\
 &\ll_R \sum_{j\ge J}(1+j)^{1/2}2^{-j/4}
        +M^{-\vartheta/4+o(1)}+M^{-30+5/4+o(1)}.
 \label{eq:dyadic-tail-l2}
\end{align}
An initial segment of an interval at stage $J$ consists of at most one complete interval at each stage from $J$ to $j_{\max}$ and a final partial interval at stage $j_{\max}$. The complete intervals used at stages $j>j_0$ are consecutive. Thus the sum over the omitted integers in their union is a difference of two partial sums over $\mathcal E_d$. It follows that
\begin{align*}
 \max_{I\in\mathcal I^{(J)}}\mathcal M(I)
 &\le \sum_{j=J}^{j_{\max}}\mathcal M_j
 +2\max_{X\le q\le X+H_R}
 \left|\sum_{\substack{X<n\le q\\ n\in\mathcal E_d}}f(n)\right|
 +\max_{I\in\mathcal I^{(j_{\max})}}\mathcal M(I).
\end{align*}
The second term is $o_{\mathbb P}(\sqrt v)$ by the estimate for $\mathcal E_d$, and the same holds for the last term by \eqref{eq:bottom}.

Therefore, by Chebyshev's inequality and $\PP(\mathcal H^c)=o(1)$, we obtain
\[
 \Prob\!\left(\max_{I\in\mathcal I^{(J)}}\mathcal M(I)>\varepsilon\sqrt v\right)
 \le \frac{9}{\varepsilon^2}
 \left\|\frac{\ind_{\mathcal H}}{\sqrt v}\sum_{j=J}^{j_{\max}}\mathcal M_j\right\|_2^2+o(1)
\]
where each of the three terms is compared with $\varepsilon\sqrt v/3$. Applying \eqref{eq:dyadic-tail-l2} and taking the upper limit as $X\to\infty$ proves the lemma.
\end{proof}

\medskip
\noindent\begin{minipage}{\linewidth}
\noindent\emph{Completion of the proof of Theorem~\ref{th:path} in the Rademacher case.} Take $N=2^{J+1}$. For fixed $J$ and sufficiently large $X$, each interval in $\mathcal I_N$ has length $RH/2^{J+1}+O(1)$ and hence meets at most two consecutive intervals of $\mathcal I^{(J)}$, each of length $RH/2^J+O(1)$. A partial sum starting in the first interval is a difference of two partial sums from its left endpoint, possibly followed by a partial sum in the second interval. Therefore,
\[
 \max_{I\in\mathcal I_N}\mathcal M(I)
 \le 3\max_{I\in\mathcal I^{(J)}}\mathcal M(I).
\]
Applying Lemma~\ref{lem:dyadic-max} with $\varepsilon/3$ in place of $\varepsilon$, we obtain
\[
 \limsup_{X\to\infty}\Prob\!\left(
 \max_{I\in\mathcal I_N}\mathcal M(I)>\varepsilon\sqrt v\right)
 \ll_{R,\varepsilon}\left(\sum_{j\ge J}(1+j)^{1/2}2^{-j/4}\right)^2.
\]
Letting $J\to\infty$ gives the estimate required at the beginning of this section and hence \eqref{eq:grid-error} along the powers of two for $H>H_0$.
\end{minipage}\par

Together with Case~1 and the joint convergence proved in Section~\ref{sec:r-increments}, this gives Theorem~\ref{th:path} by Lemma~\ref{lem:path-criterion}. Section~\ref{sec:necessity} now gives the necessity of $L/H\to\infty$. Under this condition, Sections~\ref{sec:window-path} and~\ref{sec:r-density} show that \eqref{eq:r-clt} holds for almost all $f$ if and only if the square-free density tends to $c_2$. This completes the proof of Theorem~\ref{th:rademacher}.

\par\smallskip
\noindent\begin{minipage}{\linewidth}
\noindent\textbf{Remark.} Suppose that $H>H_0$. We have $F_{u,X}(t)\to t$ uniformly on $[0,1]$ by the square-free counting estimate~\cite[Theorem~333]{HW} with error term $O(\sqrt X)$. Then by applying the continuous mapping theorem to the function $w\mapsto\sup_{0\le t\le1}|w(t)|$, we obtain for any fixed $y>0$
\[
 \lim_{X\to\infty}\PP\left(
   \max_{0\le k\le H}\left|\sum_{u<n\le u+k} f(n)\right|>y\sqrt v\right)
 =\PP\left(\sup_{0\le t\le1}|B_2(t)|>y\right)
 \le 4e^{-y^2/2}.
\]
Indeed, by the reflection principle~\cite[Theorems~2.19 and~2.21]{MP} the maxima of $B_2$ and $-B_2$ both have the distribution of $|N(0,1)|$. This gives the inequality and also shows that the absolute maximum has a continuous distribution.
\end{minipage}\par

\section*{AI declaration}

The authors independently found that comparing the properly normalized short sums with successive increments of Brownian motion through the empirical characteristic function leads to a central limit theorem for $H\to\infty$, $H=o(X)$, with a starting point interval of length $L$ satisfying $L/H\to\infty$.
In seeking to establish functional convergence to Brownian motion, discussions with ChatGPT helped the authors identify suitable inequalities, notably the \mbox{Carleson-Hunt} and Bonami inequalities, and develop the maximal partial sum estimates.
ChatGPT was also used to improve the presentation and check for errors.
The authors have carefully verified the arguments and take full responsibility for the mathematical content of this paper.


\begin{thebibliography}{99}
\small\raggedright
\setlength{\itemsep}{0.6pt}
\setlength{\parsep}{0pt}\setlength{\parskip}{0.6pt}
\bibitem{BillingsleyPM} P. Billingsley, \emph{Probability and Measure}, 3rd ed., Wiley, New York, 1995.
\bibitem{Billingsley} P. Billingsley, \emph{Convergence of Probability Measures}, 2nd ed., Wiley, New York, 1999.
\bibitem{Bonami} A.~Bonami, \href{https://doi.org/10.5802/aif.357}{\'Etude des coefficients de Fourier des fonctions de $L^p(G)$}, \emph{Ann. Inst. Fourier (Grenoble)} \textbf{20} (1970), no.~2, 335--402.
\bibitem{Burkholder} D.~L. Burkholder, \href{https://www.numdam.org/item/AST_1988__157-158__75_0/}{Sharp inequalities for martingales and stochastic integrals}, \emph{Ast\'erisque} \textbf{\mbox{157--158}} (1988), 75--94.
\bibitem{Caich} R. Caich, Random multiplicative functions and typical size of character in short intervals, \href{https://arxiv.org/abs/2402.06426v1}{arXiv:2402.06426v1}.
\bibitem{CS} S. Chatterjee and K. Soundararajan, \href{https://doi.org/10.1093/imrn/rnr023}{Random multiplicative functions in short intervals}, \emph{Int. Math. Res. Not.} (2012), 479--492.
\bibitem{DS} A. Defant and I. Schoolmann, \href{https://doi.org/10.1016/j.jfa.2020.108569}{Variants of a theorem of Helson on general Dirichlet series}, \emph{J. Funct. Anal.} \textbf{279} (2020), 108569.
\bibitem{HW} G.~H. Hardy and E.~M. Wright, \emph{An Introduction to the Theory of Numbers}, 4th ed., Clarendon Press, Oxford, 1960.
\bibitem{HarperLow} A.~J. Harper, \href{https://doi.org/10.1017/fmp.2019.7}{Moments of random multiplicative functions, I: Low moments, better than squareroot cancellation, and critical multiplicative chaos}, \emph{Forum Math. Pi} \textbf{8} (2020), e1.
\bibitem{Harper} A.~J. Harper, \href{https://doi.org/10.1017/S1474748025000039}{A note on character sums over short moving intervals}, \emph{J. Inst. Math. Jussieu} \textbf{24} (2025), 1395--1427.
\bibitem{HSX} A.~J. Harper, K. Soundararajan and M.~W. Xu, Distribution of random multiplicative functions in short intervals, with proper normalization, \href{https://arxiv.org/abs/2606.29040v1}{arXiv:2606.29040v1}.

\bibitem{Lalley} S.~P. Lalley, \href{https://galton.uchicago.edu/~lalley/Courses/383/Lindeberg.pdf}{The martingale central limit theorem}, University of Chicago lecture notes (2014).
\bibitem{Meaney} C. Meaney, \href{https://maths.anu.edu.au/files/CMAProc42-meaney.pdf}{Remarks on the \mbox{Rademacher-Menshov} theorem}, \emph{Proc. Centre Math. Appl. Austral. Nat. Univ.} \textbf{42} (2007), 100--110.
\bibitem{MP} P. M\"orters and Y. Peres, \emph{Brownian Motion}, Cambridge University Press, Cambridge, 2010.
\bibitem{Nosal} P. Nosal, On the distribution of very short character sums, \href{https://arxiv.org/abs/2512.02915v1}{arXiv:2512.02915v1}.
\bibitem{Pandey} M. Pandey, Squarefree numbers in short intervals, \href{https://arxiv.org/abs/2401.13981v3}{arXiv:2401.13981v3}.
\bibitem{PWX} M. Pandey, V.~Y. Wang and M.~W. Xu, \href{https://doi.org/10.2140/ant.2024.18.389}{Partial sums of typical multiplicative functions over short moving intervals}, \emph{Algebra \textup{\&} Number Theory} \textbf{18} (2024), 389--408.
\bibitem{Rudin} W. Rudin, \emph{Principles of Mathematical Analysis}, 3rd ed., McGraw-Hill, New York, 1976.
\bibitem{Shiu} P. Shiu, \href{https://doi.org/10.1515/crll.1980.313.161}{A \mbox{Brun-Titschmarsh} theorem for multiplicative functions}, \emph{J. Reine Angew. Math.} \textbf{313} (1980), 161--170.
\bibitem{SX} K. Soundararajan and M.~W. Xu, \href{https://doi.org/10.1007/s11854-023-0331-y}{Central limit theorems for random multiplicative functions}, \emph{J. Anal. Math.} \textbf{151} (2023), 343--374.
\bibitem{R} R. Zhu and T. Zhang, Distribution of Rademacher random multiplicative functions in short intervals, with proper normalization, \href{https://arxiv.org/abs/2611.30763v2}{arXiv:2611.30763v2}.
\end{thebibliography}
\end{document}